\documentclass[10pt]{amsart}
\date{November 30, 2026}

\usepackage{iftex}
\ifpTeX
  \PassOptionsToPackage{dvipdfmx}{graphicx}
  \PassOptionsToPackage{dvipdfmx}{hyperref}
\fi

\usepackage{graphicx}
\usepackage{booktabs,tabularx}
\usepackage{needspace}
\usepackage{hyperref}
\hypersetup{hidelinks}
\numberwithin{equation}{section}

\theoremstyle{plain}
\newtheorem{theorem}{Theorem}[section]
\newtheorem{introtheorem}{Theorem}
\newtheorem{introcorollary}[introtheorem]{Corollary}

\newtheorem{proposition}[theorem]{Proposition}
\newtheorem{fact}[theorem]{Fact}
\newtheorem{lemma}[theorem]{Lemma}

\theoremstyle{remark}
\newtheorem{definition}[theorem]{Definition}
\newtheorem{remark}[theorem]{Remark}
\newtheorem{example}[theorem]{Example}

\newcommand{\R}{\mathbb R}
\newcommand{\vect}[1]{\boldsymbol{#1}}

\title{Intrinsic invariants of $(3,4)$-cuspidal edges}

\author{Yuki Hattori}

\author{Atsufumi Honda}
\address[A.\ Honda]{Department of Applied Mathematics,
Yokohama National University, 
Hodogaya, Yokohama 240-8501, Japan}
\email{honda-atsufumi-kp@ynu.ac.jp}
\thanks{Corresponding author: Atsufumi Honda}

\author{Kaoru Iino}
\address[Y.\ Hattori and K.\ Iino]{Department of 
Mathematics, Physics, Electrical Engineering and Computer Science, 
Yokohama National University, 
Hodogaya, Yokohama 240-8501, Japan}
\email{iino-kaoru-rb@ynu.jp}

\dedicatory{Dedicated to Professor Masaaki Umehara and 
Professor Kotaro Yamada
on the occasions of their 65th birthdays}

\begin{document}

\begin{abstract}
For $(3,4)$-cuspidal edges, 
the sign of the singular curvature is not well-defined.
It is therefore natural to ask
whether there is an intrinsic invariant whose sign determines
the local shape of a $(3,4)$-cuspidal edge.
In this paper, we introduce two geometric invariants,
the \emph{$(3,4)$-characteristic curvature} $\kappa_{3,4}$ and 
the \emph{$(3,5)$-characteristic curvature} $\kappa_{3,5}$, 
of $3$-type edges.
We prove that both are intrinsic invariants.
The nonvanishing of $\kappa_{3,4}$ characterizes generic
$(3,4)$-cuspidal edges, and its sign determines their local shape.
The vanishing of both $\kappa_{3,4}$ and $\kappa_{3,5}$ 
along the singular curve
characterizes bounded Gaussian curvature.
In particular, a $(3,4)$-cuspidal edge has bounded Gaussian curvature
if and only if its singular set image lies in a straight line.
We also give an intrinsic criterion for generic $(3,5)$-cuspidal
edges and prove that both singularity types are preserved by local
isometries at corresponding generic points.
\end{abstract}

\maketitle

\section{Introduction}\label{sec:introduction}
\begin{figure}[!htb]
\centering
\includegraphics[width=0.29\textwidth,
keepaspectratio,
trim=0 90 0 40,clip]{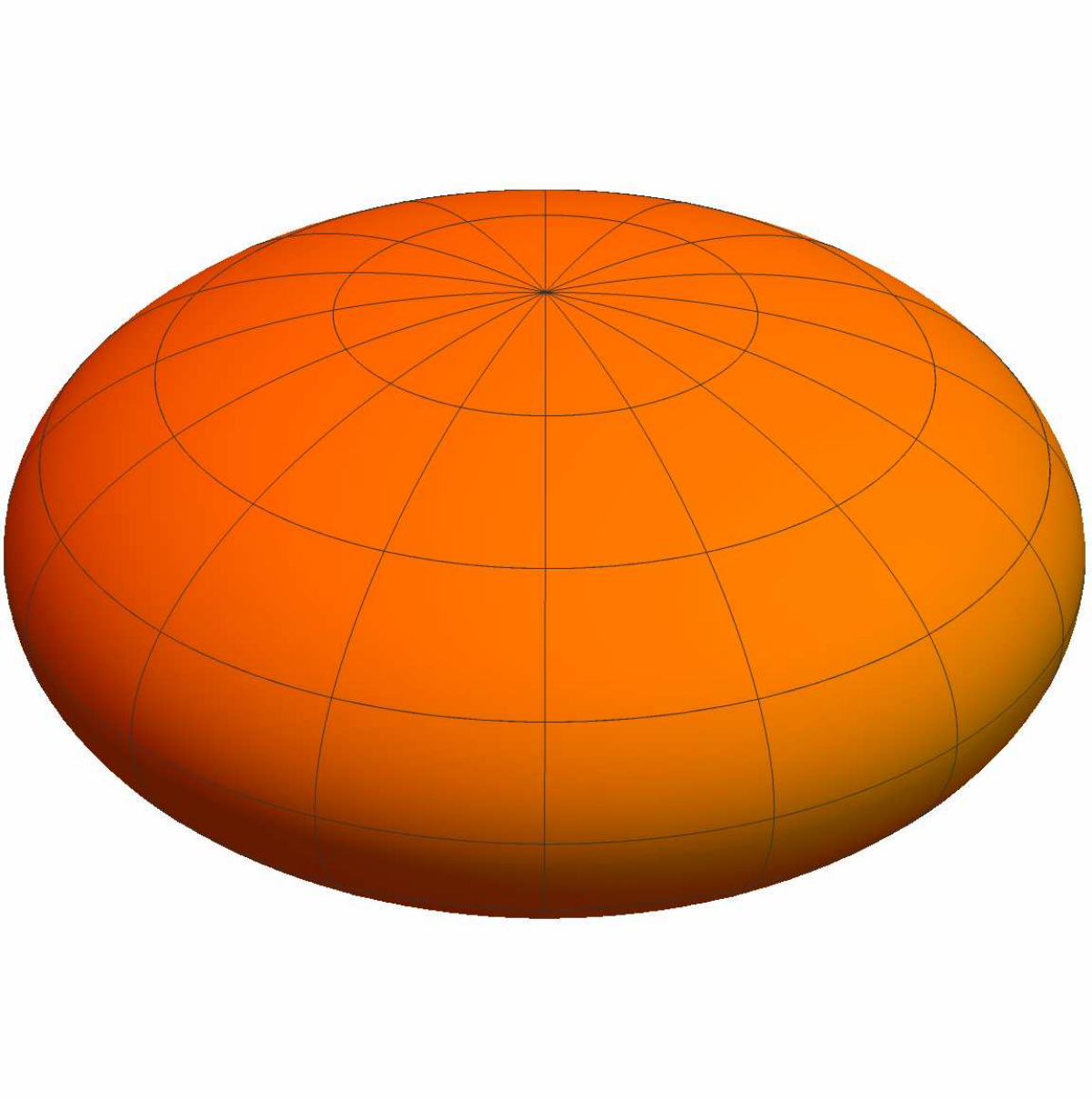}
\hspace{4mm}
\includegraphics[width=0.29\textwidth,keepaspectratio,
trim=5 20 5 0,clip]{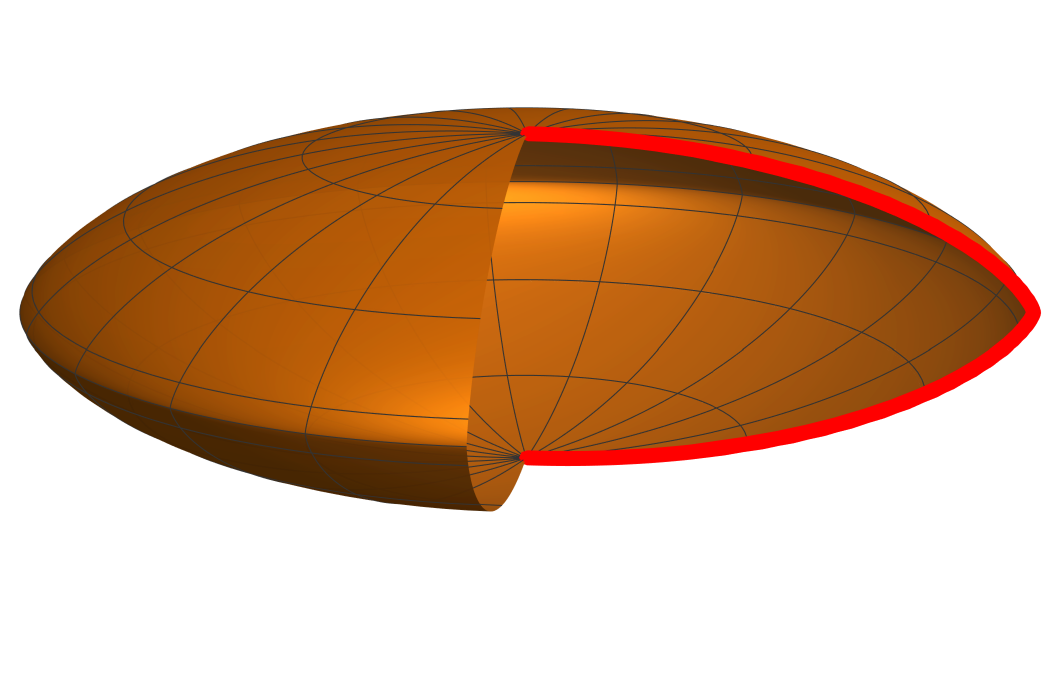}
\hspace{4mm}
\includegraphics[width=0.29\textwidth,keepaspectratio,
trim=15 0 15 20,clip]{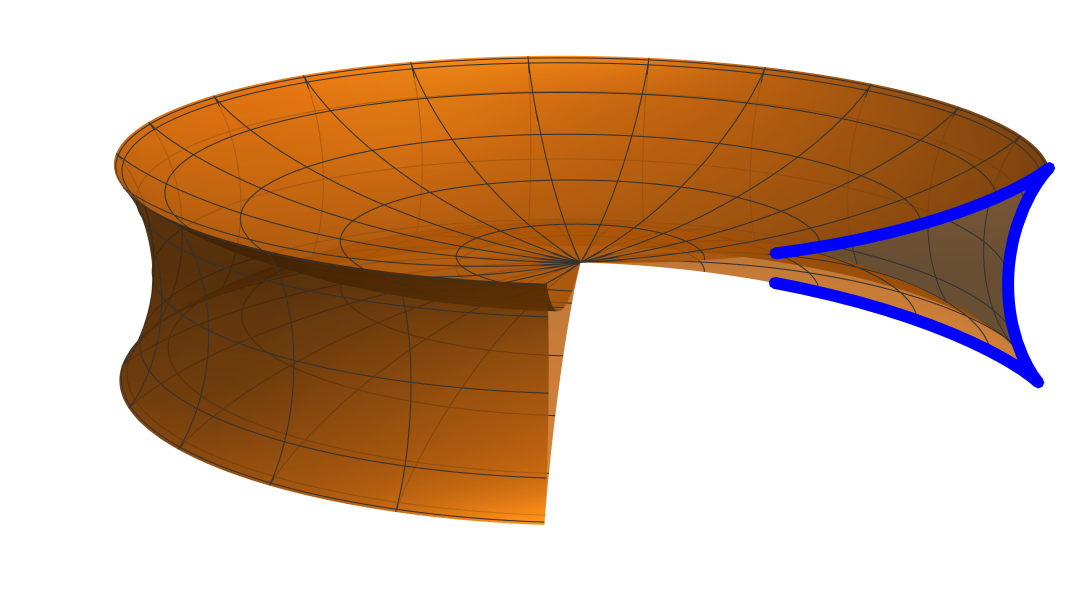}
\caption{A rotational ellipsoid (left) and two parallel surfaces
(center and right). The surface in the center has $(3,4)$-cuspidal
edges, and the surface on the right has ordinary cuspidal edges.}
\label{fig:ellipse-parallel-surface}
\end{figure}

Many studies on the differential geometry of fronts and frontals
have focused on invariants at non-degenerate singular points.
See \cite{SUY_annals,MSUY,HHNSUY}, for example.
Ordinary cuspidal edges are fundamental examples of such singularities.
Degenerate singularities also arise naturally.
For example, consider parallel surfaces of 
a rotational ellipsoid in Figure~\ref{fig:ellipse-parallel-surface}.
As the inward distance increases, the first singularities are
$(3,4)$-cuspidal edges.
For distances slightly beyond this value, 
all singularities are ordinary cuspidal edges
(see Example~\ref{ex:ellipsoid-parallel}).

\vspace{-4mm}

An important invariant of ordinary cuspidal edges is 
the singular curvature $\kappa_s$, 
introduced by Saji, Umehara and Yamada~\cite{SUY_annals}.
It is determined by the first fundamental form, and hence, 
$\kappa_s$ is an intrinsic invariant. Moreover,
the sign of $\kappa_s$ describes the local shape 
\cite[Corollary~1.18]{SUY_annals}.
It also appears in Gauss--Bonnet type formulas
\cite{SUY_annals,SUY_CTB,Kossowski2002}.
However, for $(3,4)$-cuspidal edges, 
the sign of the analogous invariant is not well-defined
(Proposition~\ref{prop:curvature-orientations}).
It is therefore natural to ask whether 
there is an intrinsic invariant
whose sign determines
the local shape of a $(3,4)$-cuspidal edge.

Throughout, 
we fix an oriented $2$-manifold $\Sigma$
and consider the singularities of a smooth map $f:\Sigma \to \R^3$.
In this paper, 
we focus on $3$-type edges, which include $(3,4)$- and
$(3,5)$-cuspidal edges.
The more general class of $m$-type edges was introduced by
Martins, Saji, dos Santos and Teramoto~\cite{MSST}.
The $2$-type edges are the generalized cuspidal edges of
\cite{HNSUY}, or equivalently, the non-degenerate singular points
of the first kind for frontals.
When $m$ is even, $m$-type edges share many geometric properties
with generalized cuspidal edges. For example, the singular
curvature $\kappa_s$ has a well-defined sign.
For odd $m$, the sign of $\kappa_s$ depends on the choice of null
orientation. This difference motivates a closer study of the first
odd case, $m=3$.

In \cite{MSST},
the \emph{$(3,4)$-cuspidal curvature} $\omega_{3,4}$ and 
the \emph{$(3,5)$-cuspidal curvature} $\omega_{3,5}$ 
for $3$-type edges were introduced.
It should be remarked that 
$\omega_{3,5}$ is defined only when 
$\omega_{3,4}$ is locally identically zero.
To remove this restriction, we introduce the
\emph{modified $(3,5)$-cuspidal curvature} $\hat\omega_{3,5}$
(Definition~\ref{def:omega35hat}). This invariant is defined
for every $3$-type edge, without any vanishing assumption on
$\omega_{3,4}$.

A further difference from generalized cuspidal edges is that,
near a $3$-type edge, the orientation of the source $\Sigma$
determines a unique \emph{adapted} unit normal vector field $\nu$.
The adaptedness is characterized by $\lambda:=\det(f_u,f_v,\nu)\geq0$
in every positively oriented local coordinate system $(u,v)$
(Definition~\ref{def:adapted-normal}).
We use this adapted normal to define the \emph{adapted limiting normal curvature}
$\tilde\kappa_{\nu}$ and the \emph{adapted singular curvature}
$\tilde\kappa_{s}$ (Definitions~\ref{def:signed-kappanu}
and~\ref{def:singular-curvature}).

We define the \emph{$(3,4)$-characteristic curvature} $\kappa_{3,4}$
and the \emph{$(3,5)$-characteristic curvature} $\kappa_{3,5}$ by
\[
\kappa_{3,4}
:=\tilde\kappa_\nu\omega_{3,4},\qquad
\kappa_{3,5}
:=\tilde\kappa_\nu\hat\omega_{3,5}
-\frac23\tilde\kappa_s(\omega_{3,4})^{2}.
\]
The value of $\kappa_{3,4}$ 
is independent of the orientation of a null vector field,
although the sign of $\kappa_{3,5}$ depends 
on this choice.
We prove that they are intrinsic invariants
(Theorem~\ref{prop:beta-delta-intrinsic}).
Our first main result is as follows.

\begin{introtheorem}\label{thm:intro_A}\label{thm:beta-shape}
Let $f:\Sigma\to\mathbb R^3$ be a frontal with a $3$-type edge
at $p\in\Sigma$.
Then, we have the following:
\begin{enumerate}
\item $\kappa_{3,4}(p)\ne0$ if and only if 
$f$ has a generic $(3,4)$-cuspidal edge at $p$.
\item $f$ is convex at $p$ if $\kappa_{3,4}(p)>0$, and
saddle-shaped at $p$ if $\kappa_{3,4}(p)<0$.
\end{enumerate}
\end{introtheorem}

\begin{figure}[!htb]
\centering
\includegraphics[
width=0.33\textwidth,
trim=40 40 20 65,
clip
]{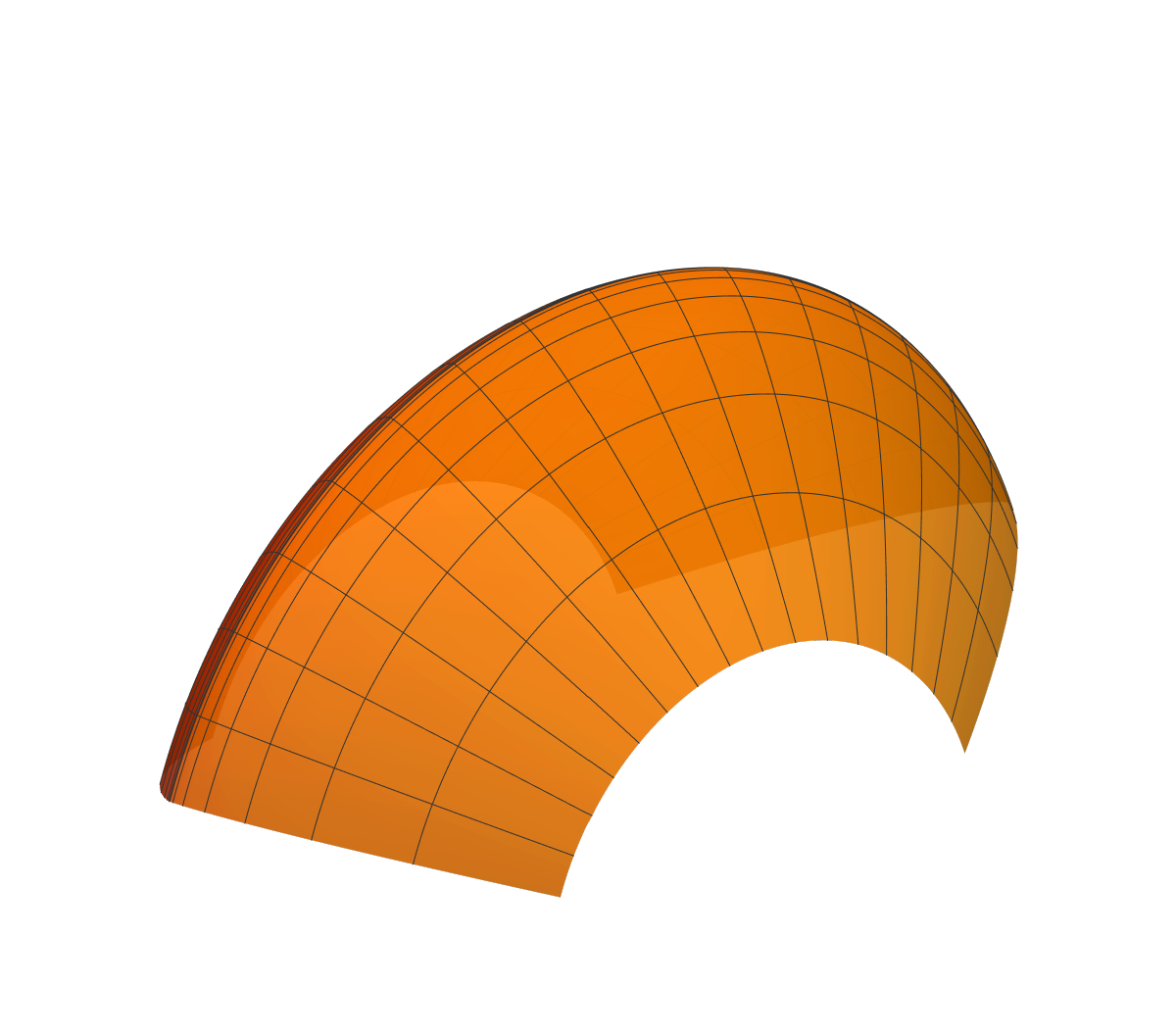}
\hspace{0.05\textwidth}%
\includegraphics[
width=0.37\textwidth,
trim=40 40 20 65,
clip
]{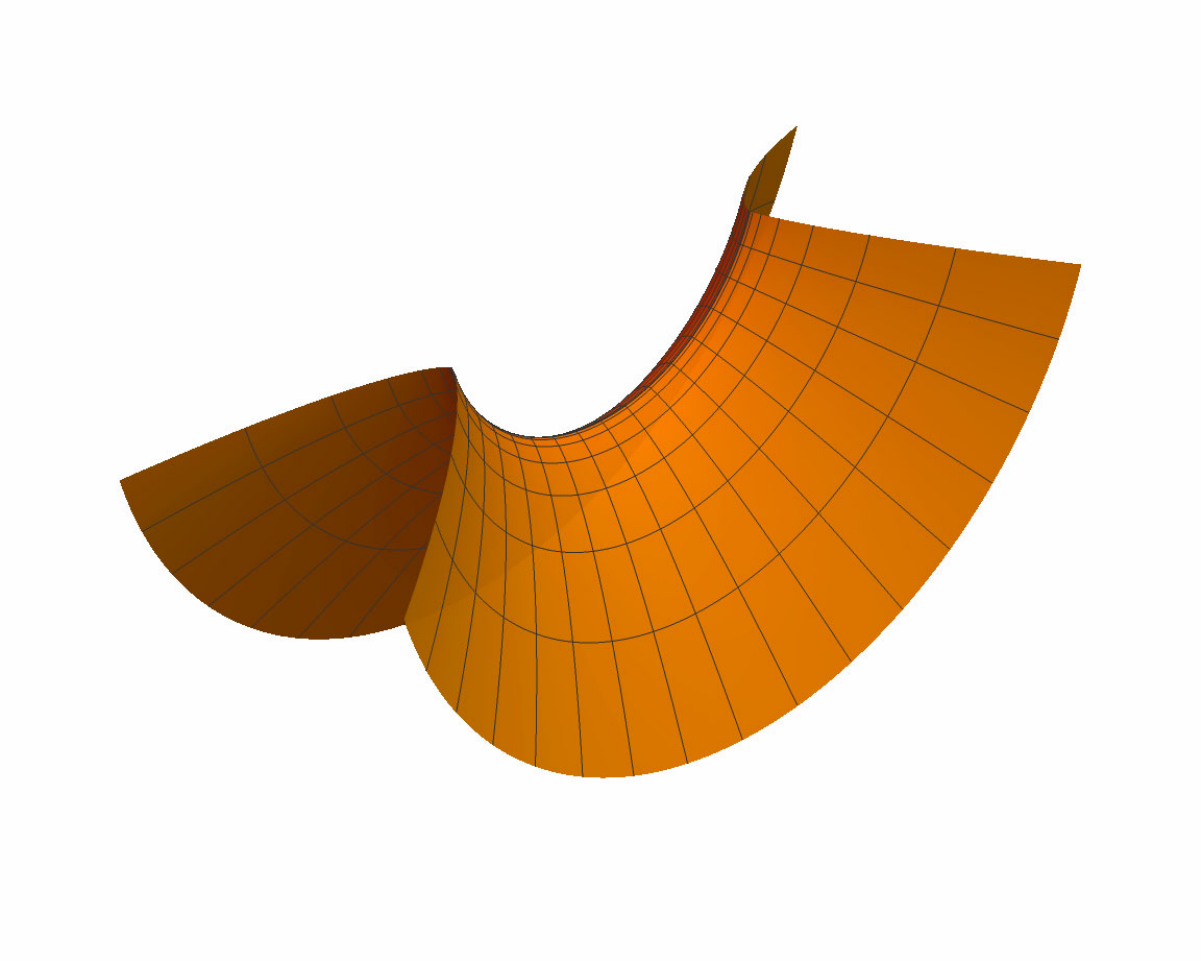}
\caption{Left: a convex $(3,4)$-cuspidal edge satisfying $\kappa_{3,4}>0$. 
Right: a saddle-shaped $(3,4)$-cuspidal edge satisfying $\kappa_{3,4}<0$.}
\label{fig:example_beta_sign}
\end{figure}

Here, genericity is equivalent to the nonvanishing of the limiting
normal curvature (Proposition~\ref{prop:generic}).
Convexity and saddle-shapedness are defined using the limiting
tangent plane in Definition~\ref{def:convex-saddle}
(cf.\ Figure~\ref{fig:example_beta_sign}).
Kokubu et al.~\cite[Proposition~1.3]{KRSUY} gave a recognition
criterion for ordinary cuspidal edges of fronts.
We establish analogous criteria for $(3,4)$- and $(3,5)$-cuspidal
edges in Theorems~\ref{thm:34-deg2-front} and
\ref{thm:35-deg2-frontal}.

\vspace{-3mm}

For generalized cuspidal edges, 
Martins, Saji, Umehara and Yamada~\cite{MSUY} introduced 
an intrinsic invariant called the \emph{product curvature}
$\kappa_\pi$.
Here $\kappa_\pi(p)\ne0$ if and only if $p$ is generic and $f$
has an ordinary cuspidal edge at $p$.
Thus Theorem~\ref{thm:intro_A} implies that the
$(3,4)$-characteristic curvature $\kappa_{3,4}$ combines the roles
of two invariants,
$\kappa_s$ and $\kappa_\pi$,
of generalized cuspidal edges.

Our second main result concerns the Gaussian curvature $K$.
On a neighborhood of a $3$-type edge, 
take a normalized adapted coordinate system $(u,v)$
(see Definition~\ref{def:nacs}).
Then $\tilde K:=v^2K$ extends smoothly across the singular set $v=0$ 
and has the following expansion:
\[
\tilde K(u,v)
=\frac{2}{3}\kappa_{3,4}(u)+
\left(\frac{1}{3}\kappa_{3,5}(u)-\frac{1}{180}G_5(u)\kappa_{3,4}(u)\right)v
+O(v^2),
\]
where $O(v^m)$ denotes a term of the form $v^m h(u,v)$ with 
a smooth function $h$ near $v=0$.
This expansion yields the following:

\begin{introtheorem}\label{thm:intro_B}\label{thm:K-bounded}
Let $f:\Sigma\to\mathbb R^3$ be a frontal with a $3$-type edge
at $p$.
Then the following conditions are equivalent:
\begin{enumerate}
\item The Gaussian curvature $K$ is bounded on $U\setminus S(f)$ for some neighborhood
$U$ of $p$.
\item Both $\kappa_{3,4}$ and $\kappa_{3,5}$ vanish identically
on $S(f)\cap U$ for some neighborhood $U$ of $p$.
\end{enumerate}
\end{introtheorem}

As a corollary, 
Theorem~\ref{thm:intro_B} gives a geometric characterization
of bounded Gaussian curvature for $(3,4)$-cuspidal edges.

\begin{introcorollary}\label{cor:C}
Let $f:\Sigma\to\mathbb R^3$ be a front with a $(3,4)$-cuspidal
edge at $p$.
Then the following conditions are equivalent:
\begin{enumerate}
\item The Gaussian curvature is bounded on $U\setminus S(f)$
for some neighborhood $U$ of $p$.
\item The image $f(S(f)\cap U)$ lies in a straight line in
$\mathbb R^3$ for some neighborhood $U$ of $p$.
\end{enumerate}
\end{introcorollary}

For ordinary cuspidal edges, the Gaussian curvature is bounded if and
only if the limiting normal curvature $\kappa_\nu$ 
vanishes along the singular curve \cite{SUY_annals}.
This does not force the singular set image to lie in a straight line.
Thus Corollary~\ref{cor:C} gives a different behavior for
$(3,4)$-cuspidal edges.
Note that the mean curvature is unbounded near every $(3,4)$-cuspidal edge
(see \cite[Proposition~2.4]{MST} and \cite[Theorem~2.17]{MSST}).

\begin{figure}[!htb]
\centering
\includegraphics[
width=1\textwidth,
trim=0 8mm 0 9mm,
clip
]{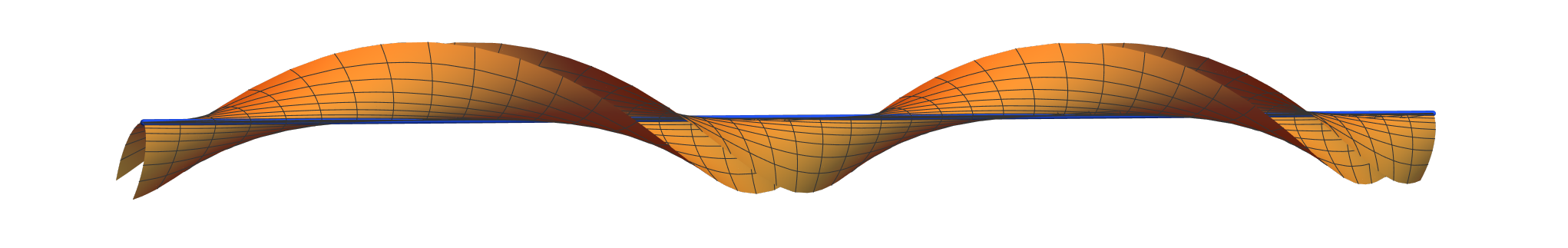}
\caption{A helicoidal $(3,4)$-cuspidal edge 
\cite[Example~3]{NSST}.
Its singular set image is a straight line.
The Gaussian curvature $K$ is bounded.
This illustrates Corollary~\ref{cor:C}.
}
\label{fig:example_K_bounded}
\end{figure}

We next ask whether local isometries preserve singularity types
at corresponding generic points.
We call this property \emph{property-$\mathcal A$}:
\[
f,\bar f\text{ are locally isometric, and }  
p,\bar p\text{ are generic}
\quad\Longrightarrow\quad f\sim_{\mathcal A}\bar f.
\]
It follows from the curvature formulas of Martins et al.~\cite{MSUY}
that cuspidal edges, swallowtails, and cuspidal cross caps have
property-$\mathcal A$ at non-degenerate singular points with nonzero
limiting normal curvature (see \cite[Proposition~4]{HNUY}).
For cuspidal edges and cuspidal cross caps, see also
\cite[Proposition~4.11]{HNSUY}.
Honda and Saji~\cite[Corollary~4.5]{HS} proved that generic
$(2,5)$-cuspidal edges also have property-$\mathcal A$.
Property-$\mathcal A$ is used to study isometric
deformations, see \cite{NUY, HNUY, HS}.
However, Hattori, Honda and Morimoto~\cite[Corollary~4.9]{HHM}
constructed locally isometric generic frontals with different
singularity types within the class of $4$-type edges.
Table~\ref{tab:intro-property-A} summarizes these results.

\begin{table}[!htb]
\centering\small
\caption{Preservation of singularity types under local isometries.}
\label{tab:intro-property-A}
\begin{tabularx}{\linewidth}{@{}
>{\raggedright\arraybackslash}X
>{\centering\arraybackslash}p{20mm}
>{\raggedright\arraybackslash}p{43mm}@{}}
\toprule
Singularity type & Property-$\mathcal A$ & Reference \\
\midrule
Cuspidal edges, swallowtails, and cuspidal cross caps
& Holds & Martins--Saji--Umehara--Yamada~\cite{MSUY}, 
Honda--Naokawa--Umehara--Yamada~\cite{HNUY} \\
$(2,5)$-cuspidal edges
& Holds & Honda--Saji~\cite{HS} \\
$(4,5)$- and $(4,5,\pm7)$-cuspidal edges
& Fails & Hattori--Honda--Morimoto~\cite{HHM} \\
$(3,4)$- and $(3,5)$-cuspidal edges
& Holds & Theorem~\ref{thm:intro_D} \\
\bottomrule
\end{tabularx}
\end{table}

This raises the question of whether any $3$-type edges have
property-$\mathcal A$.
Applying Theorem~\ref{thm:intro_A} and the intrinsic criterion for
$(3,5)$-cuspidal edges (Theorem~\ref{thm:intrinsic-criteria}), we
show that $(3,4)$- and $(3,5)$-cuspidal edges both have this property.

\begin{introtheorem}\label{thm:intro_D}
Let $f:\Sigma\to\mathbb R^3$ and
$g:\bar\Sigma\to\mathbb R^3$ be locally isometric frontals,
and let $p$ and $\bar p$ be corresponding generic singular points.
Then, for $j=4,5$, $f$ has a $(3,j)$-cuspidal edge at $p$ if and
only if $g$ has a $(3,j)$-cuspidal edge at $\bar p$.
\end{introtheorem}

This paper is organized as follows.
Section~\ref{sec:prelim} recalls the geometric invariants and genericity
for $3$-type edges.
Section~\ref{sec:intrinsic} defines the two characteristic curvatures
and proves their intrinsicity using normalized adapted coordinate systems.
Section~\ref{sec:main-proofs} proves the main results and gives
locally isometric non-generic examples with different singularity types.
Appendix~\ref{app:recognition} contains the proofs concerning
the recognition criteria.

\section{Preliminaries}\label{sec:prelim}

In this section, we recall $3$-type edges and 
the geometric invariants used to define
the two characteristic curvatures in Section~\ref{sec:intrinsic}.
Throughout this paper, all maps, functions, and vector fields are smooth.
The manifolds $\Sigma$ and $\bar\Sigma$ are two-dimensional.
We denote by $\langle\ ,\ \rangle$, $\|\ \|$, and $\times$ 
the standard Euclidean inner product, norm, and cross product on 
$\mathbb{R}^3$, respectively.
Let $\mathbb S^2$ denote the unit sphere in $\mathbb R^3$.
Subscripts denote partial derivatives, and
$f_{v^j}:=\partial^j f/\partial v^j$.
For a vector field $\eta$, the symbol $\eta^j f$ denotes the
$j$-fold directional derivative.

\subsection{$(3,4)$-cuspidal edges and $3$-type edges}
A point $p\in\Sigma$ is called a \emph{singular point} 
of a map $f:\Sigma\to\mathbb{R}^3$ if $f$ is not an immersion at $p$, that is, if $\operatorname{rank}(df)_p<2$.
The set of all singular points of $f$ is denoted by
$S(f):=\{q\in\Sigma\mid \operatorname{rank}(df)_q<2\}$.
Two map-germs are \emph{$\mathcal A$-equivalent} 
if they differ by diffeomorphism-germs of the
source and target.

\begin{definition}
\label{def:m-type_edge}
Let $f:\Sigma\to\mathbb{R}^3$ be a map.
For $j=4,5$, a point $p\in\Sigma$ is called a 
\emph{$(3,j)$-cuspidal edge} of $f$ 
if the map-germ $f$ at $p$
is $\mathcal A$-equivalent to the map-germ at the origin of
$(u,v)\mapsto(v^3,v^j,u)$.
More generally, 
for an integer $m\ge2$,
a point $p\in\Sigma$ is called 
an \emph{$m$-type edge} 
if $f$ at $p$ is $\mathcal A$-equivalent 
to the map-germ at the origin of
\[
\mathbb{R}^2\ni(u,v)\longmapsto
\bigl(v^m,v^{m+1}\rho(u,v),u\bigr)
\in\mathbb{R}^3
\]
for some smooth function $\rho(u,v)$ \cite{MSST}.
\end{definition}

\begin{figure}[!htb]
\centering
\includegraphics[
width=0.3\textwidth,
trim=15 180 15 160,
clip
]{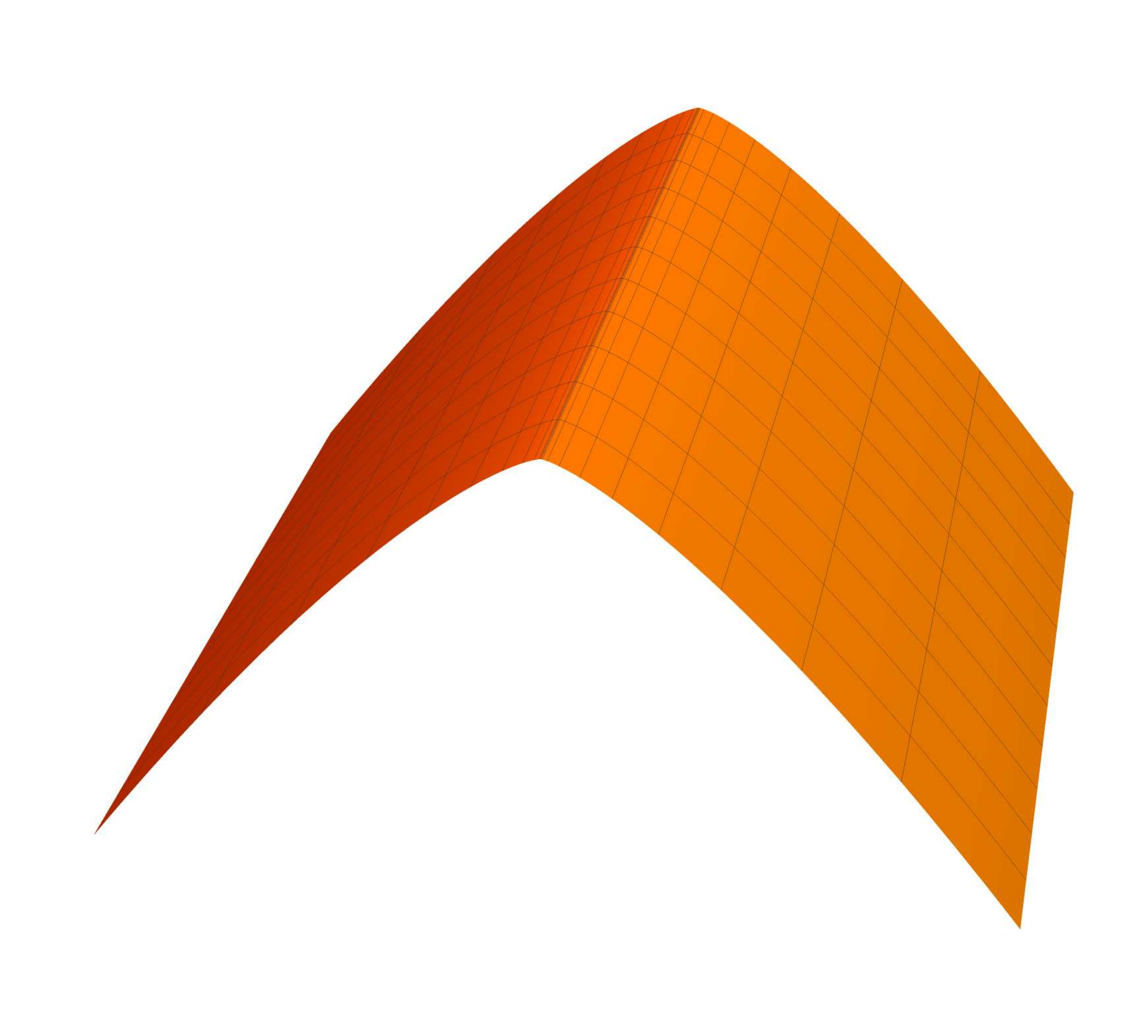}%
\hspace{+0.1\textwidth}%
\includegraphics[
width=0.25\textwidth,
trim=15 120 15 100,
clip
]{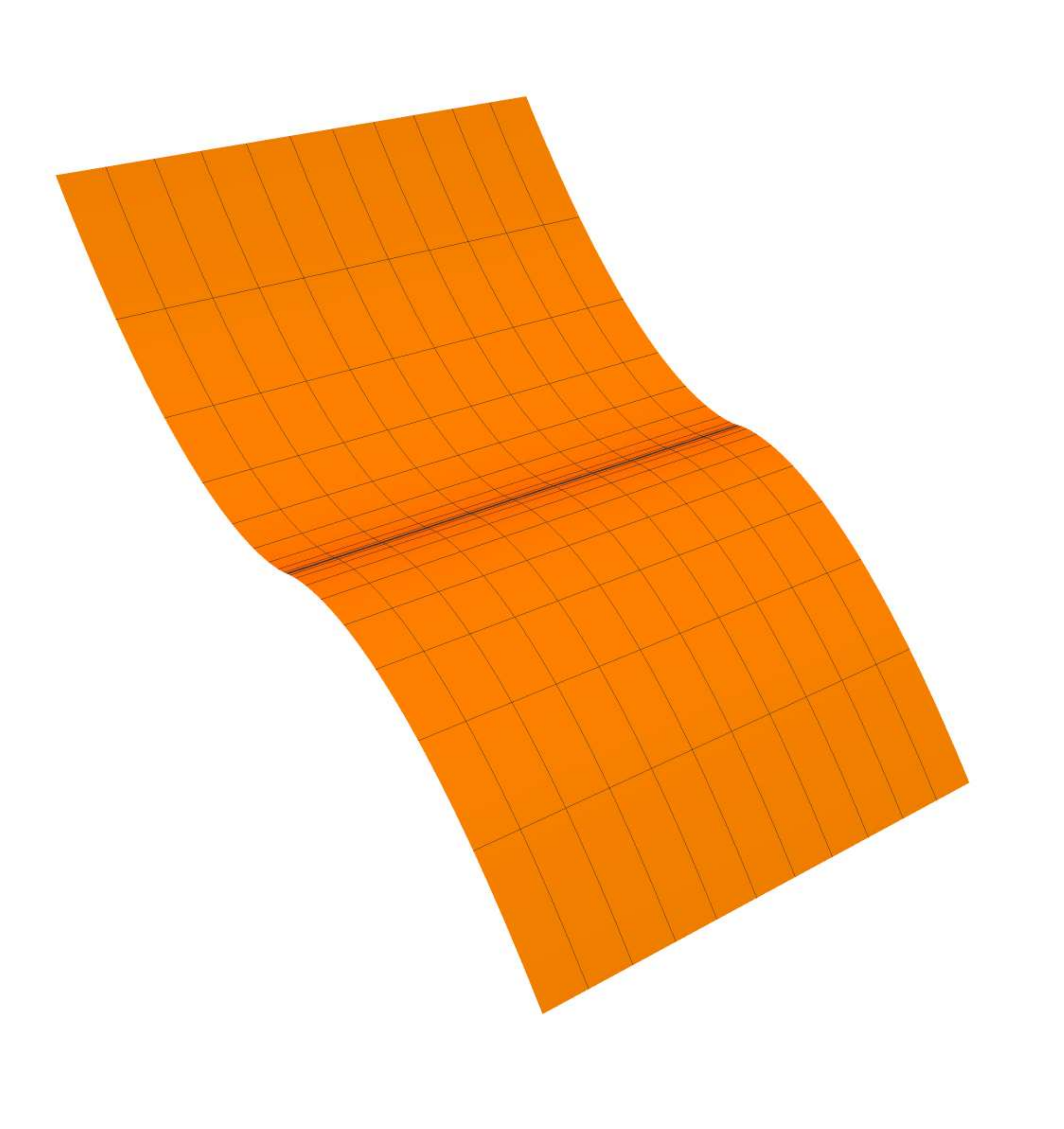}
\caption{The standard $(3,4)$-cuspidal edge
(left) and the standard $(3,5)$-cuspidal edge
(right).}
\label{fig:34_cusp_35_cusp}
\end{figure}

Both $(3,4)$- and $(3,5)$-cuspidal edges are $3$-type edges.
For $j=4,5$, we call $f^{\rm std}_{3,j}(u,v):=(v^3,v^j,u)$
the \emph{standard $(3,j)$-cuspidal edge}
(see Figure~\ref{fig:34_cusp_35_cusp}).
The class of $2$-type edge germs coincides with that 
of generalized cuspidal edge germs introduced in \cite{HNSUY}.

\subsection{Criteria for $3$-type edges}
To state a criterion for $3$-type edges, 
we first recall the notions of singular directions, 
null directions, singular points of the first kind, and frontals.

\begin{definition}\label{def:first-kind}
Let $f : \Sigma \to \R^3$ be a $C^\infty$-map, 
and assume that the singular set 
$S(f)$ is a $1$-dimensional submanifold
(a regular curve) of $\Sigma$ near 
a singular point $p$.
Furthermore, 
suppose that $p$ is a \emph{rank one singular point}, 
that is, $\operatorname{rank}(df)_p = 1$.
\begin{enumerate}
\item A nonzero vector $\xi_p\in T_pS(f)$ is called 
a \emph{singular vector} at $p$, and the one-dimensional subspace 
$T_pS(f) =\operatorname{span}_{\mathbb R}\{\xi_p\} 
\subset T_p\Sigma$ 
is called the \emph{singular direction} at $p$.
A smooth nonvanishing vector field $\xi$ 
defined on a neighborhood $U\subset\Sigma$ of $S(f)$ 
is called a \emph{singular vector field} if $\xi_q\in T_qS(f)$ 
holds for every $q\in S(f)\cap U$.
\item
A nonzero vector 
$\eta_p\in\ker(df)_p$ is called a \emph{null vector} at $p$, 
and the one-dimensional subspace
$\ker(df)_p =\operatorname{span}_{\mathbb R}\{\eta_p\}
\subset T_p\Sigma$
is called the \emph{null direction} at $p$.
A smooth nonvanishing vector field $\eta$ 
defined on a neighborhood $U\subset\Sigma$ of $S(f)$ 
is called a \emph{null vector field} 
if $\eta_q\in\ker(df)_q$ holds for every $q\in S(f)\cap U$.
\item
If the singular direction and the null direction at $p$ are distinct, 
that is, if $T_pS(f) \ne \ker(df)_p$, 
then $p$ is called a \emph{singular point of the first kind}.
Otherwise, $p$ is called a \emph{singular point of the second kind}.
\item
An orientation of the line bundle $\ker(df)|_{S(f)}$
is called a \emph{null orientation}.
\end{enumerate}
\end{definition}

Locally, a null orientation is represented by a nonzero smooth 
null vector field.
Two such fields $\eta$ and $\widetilde\eta$ determine the same
null orientation if and only if $\widetilde\eta=a\eta$
along $S(f)$ for a positive smooth function $a$.
Replacing $\eta$ by $-\eta$ reverses the null orientation.

\begin{definition}\label{def:frontal_wave_front}
A map $f:\Sigma\to\mathbb R^3$ is a \emph{frontal} 
if each point has a neighborhood $U$ admitting a smooth map 
$\nu:U\to\mathbb S^2$ satisfying
$\langle df,\nu\rangle=0$.
Such a $\nu$ is called a \emph{unit normal vector field} along $f$.
The map $f$ is a \emph{front at $p$} if, for some such $\nu$, 
the lift $(f,\nu)$ is an immersion into 
$\mathbb R^3\times\mathbb S^2$ at $p$.
\end{definition}

The following criterion for $3$-type edges is then obtained.

\begin{fact}[{\cite[Proposition 2.2]{MSST}}]
\label{fact:criterion-m-type-edge}
Let $f : \Sigma \to \R^3$ be a frontal, and let $p\in \Sigma$ be a rank one singular point.
Assume that the singular set $S(f)$ is a regular curve near $p$,
and let $\xi$ be a singular vector field.
Assume also that $p$ is a singular point of the first kind.
Then, $f$ is a $3$-type edge at $p$ if and only if there exists a null vector field $\eta$ satisfying
\begin{align}
\label{itm:cri1}
 & \eta f=\eta^2 f=0\quad \text{on } S(f), \\
\label{itm:cri2}
 & \xi f(p)\quad \text{and} \quad
\eta^{3}f(p) \quad\text{are linearly independent}.
\end{align}
\end{fact}

We call a pair $(\xi,\eta)$ satisfying \eqref{itm:cri1} and \eqref{itm:cri2}
\emph{admissible}.
After shrinking the neighborhood, the independence holds along
the singular curve.
For an oriented source, an admissible pair is \emph{positively oriented}
if $(\xi_q,\eta_q)$ agrees with the source orientation along $S(f)$.
In what follows, we use the abbreviation ``\emph{POAP}'' for a
positively oriented admissible pair $(\xi,\eta)$.

\subsection{Geometric invariants at singular points}

We define the invariants and intrinsic invariants
used in this paper as follows.

\begin{definition}
\label{def:intrinsic}
Let $f:\Sigma\to\mathbb{R}^3$ be a $C^\infty$-map and $p\in\Sigma$.
A value $J(f,p)$ determined by $f$ and $p$ 
is said to be a \emph{geometric invariant} if
$
\left|J(f,p)\right|
=
\left|
J\left(
T\circ f\circ\varphi^{-1},
\varphi(p)
\right)
\right|
$
holds for any isometry $T$ of $\mathbb{R}^3$ 
and any diffeomorphism $\varphi$ of $\Sigma$.
\begin{enumerate}
\item Let $ds_f^2$ and $ds_{\bar f}^2$ 
be the first fundamental forms of $f:\Sigma\to\mathbb{R}^3$ 
and $\bar f:\bar\Sigma\to\mathbb{R}^3$, respectively.
We say that $f$ and $\bar f$ are 
\emph{isometric} at $p$ and $\bar p$ 
if there exists a diffeomorphism-germ 
$\varphi:(\Sigma,p) \to (\bar\Sigma,\bar p)$ such that
$
\varphi^*ds_{\bar f}^2=ds_f^2.
$
\item A geometric invariant $J(f,p)$ is said 
to be an \emph{intrinsic invariant} if
$
|J(f,p)|=|J(\bar f,\bar p)|
$
holds for any map 
$\bar f:\bar\Sigma\to\mathbb{R}^3$ 
that is isometric to $f$ near $p$ and $\bar p$, 
and for which $J(\bar f,\bar p)$ is defined.
A geometric invariant is said to be an 
\emph{extrinsic invariant} if it is not an intrinsic invariant.
\end{enumerate}
\end{definition}

\begin{definition}\label{def:limiting_normal_curvature}
Let $f : \Sigma \to \R^3$ be a frontal with a singular point $p$ of the first kind,
and let $\nu$ be a unit normal field.
Take a parametrization $\gamma$ of $S(f)$ with $\gamma(0)=p$ and
set $\hat\gamma=f\circ\gamma$.
The \emph{limiting normal curvature} is
\begin{equation}\label{eq:kappanu}
\kappa_\nu(p)=
\frac{\langle\hat\gamma''(0),\nu(p)\rangle}
{\|\hat\gamma'(0)\|^2}.
\end{equation}
\end{definition}

It is independent of the parametrization of $\gamma$.

\begin{definition}\label{def:generic}
A singular point $p$ of the first kind is \emph{generic} if
$\hat\gamma'(0)$ and $\hat\gamma''(0)$ are linearly independent
and their osculating plane
\[
f(p)+\operatorname{span}
\{\hat\gamma'(0),\hat\gamma''(0)\}
\]
differs from the limiting tangent plane
$LT_p:=f(p)+\nu(p)^\perp$.
\end{definition}

This extends the characterization of generic cuspidal edges in
\cite[Corollary~3.6]{SUY_annals}.

\Needspace{6\baselineskip}
\begin{proposition}\label{prop:generic}
A $3$-type edge is generic at $p$ if and only if
$\kappa_\nu(p)\ne0$.
\end{proposition}
\begin{proof}
The nonzero vector $\hat\gamma'(0)$ belongs to $\nu(p)^\perp$.
Thus $\langle\hat\gamma''(0),\nu(p)\rangle\ne0$ holds exactly
when the two derivatives are independent and their span differs
from $\nu(p)^\perp$.
\end{proof}

\subsection{Cuspidal curvatures}
We recall two curvatures of $3$-type edges from \cite{MSST}.
They will be used to define the characteristic curvatures and to
recognize $(3,4)$- and $(3,5)$-cuspidal edges.

Fix a local source orientation, and choose a positively oriented
admissible pair $(\xi,\eta)$.
For $\omega_{3,5}$, also fix the null orientation represented by $\eta$.
All quantities below are evaluated along $S(f)$.

\begin{fact}[{\cite[Propositions~2.10 and~2.13]{MSST}}]
\label{fact:omega}
Let $f : \Sigma \to \R^3$ be a frontal 
having a $3$-type edge at $p$.
For a positively oriented admissible pair $(\xi,\eta)$, we define 
\begin{equation}\label{eq:omega34}
\omega_{3,4}(p):=
\frac{\|\xi f\|^{4/3}
\det(\xi f,\eta^3f,\eta^4f)}
{\|\xi f\times\eta^3f\|^{7/3}}(p),\qquad
\omega_{3,5}(p):=
\frac{\|\xi f\|^{5/3}
\det(\xi f,\eta^3f,\eta^5f)}
{\|\xi f\times\eta^3f\|^{8/3}}(p).
\end{equation}
Then, 
$\omega_{3,4}(p)$ is independent of the choice of positively oriented admissible pair,
and is called the \emph{$(3,4)$-cuspidal curvature}.
Moreover, if $\omega_{3,4}\equiv0$ along the singular curve, 
$\omega_{3,5}(p)$ is independent of 
the choice of positively oriented admissible pair $(\xi,\eta)$
such that $\eta$ represents the chosen null orientation.
The value $\omega_{3,5}(p)$ is called the \emph{$(3,5)$-cuspidal curvature}.
When we reverse the null orientation,
$\omega_{3,4}$ is preserved and 
the sign of $\omega_{3,5}$ is reversed.
\end{fact}

The front criterion below will be used in the proofs of
Theorem~\ref{thm:intro_A} and Theorem~\ref{thm:intrinsic-criteria}.

\begin{fact}[{\cite[p.~482]{MSST}}]\label{fact:front-omega34}
A frontal with a $3$-type edge at $p$ is a front at $p$ if and
only if $\omega_{3,4}(p)\ne0$.
\end{fact}

\section{\texorpdfstring{Characteristic curvatures of $3$-type edges}{Characteristic curvatures of 3-type edges}}
\label{sec:intrinsic}
In this section,
we define the two characteristic curvatures and prove that 
they are determined by the first fundamental form.
The limiting normal curvature depends on the choice of unit normal.
Moreover, when $\omega_{3,4}$ does not vanish, 
$\omega_{3,5}$ depends on the choice of admissible pair.
We address these points by choosing an adapted normal and introducing
a modified $(3,5)$-cuspidal curvature.
Throughout this section, 
$f:U\to\mathbb R^3$ has a $3$-type edge, 
and $U$ is a sufficiently small neighborhood of a singular point.
Give $U$ an orientation and fix a null orientation along $S(f)$.
In this section, we also fix 
a positively oriented admissible pair (POAP) $(\xi,\eta)$
with $\eta$ pointing in the chosen null direction.

\subsection{Adapted normal and signed curvatures}
\label{sec:adapted-normal}
We choose a unit normal vector field $\nu$ from the source orientation 
and fix the signs of the curvatures along the singular curve.

\begin{definition}
\label{def:adapted-normal}
A unit normal vector field $\nu : U \to \mathbb S^2$ is 
said to be \emph{adapted} if
\[
\det(f_u,f_v,\nu)\ge0
\]
for every positively oriented coordinate system $(u,v)$ on $U$.
\end{definition}

Let $\nu_{\mathrm{ad}}$ denote the adapted unit normal vector field.

\begin{proposition}\label{prop:adapted-normal}
The adapted unit normal exists and is unique after shrinking $U$.
For any POAP $(\xi,\eta)$, it satisfies
\begin{equation}
\nu_{\mathrm{ad}}
=\frac{\xi f\times\eta^3f}{\|\xi f\times\eta^3f\|}
\qquad\text{on }S(f).
\label{eq:adapted-normal-trace}
\end{equation}
\end{proposition}
\begin{proof}
Integrating an admissible null field gives positively oriented adapted coordinates with
$f_v=v^2\psi$ and $f_u\times\psi\ne\mathbf0$.
Then
$
\nu_{\mathrm{ad}}={(f_u\times\psi)}/{\|f_u\times\psi\|}
$
has the required property.
The condition is unchanged by a positive coordinate change.
It determines the normal at every regular point, so uniqueness follows by continuity.
To obtain \eqref{eq:adapted-normal-trace}, straighten $\eta$
and use $f_{v^3}=2\psi$ on $v=0$.
\end{proof}
Note that \eqref{eq:adapted-normal-trace} is available only on the singular curve.

\begin{definition}
\label{def:signed-kappanu}
The \emph{adapted limiting normal curvature} $\tilde\kappa_\nu$ 
at a $3$-type edge singular point $p\in S(f)$ is defined by
\begin{equation}
\tilde\kappa_\nu(p)
:=\kappa_{\nu_{\mathrm{ad}}}(p)
=\frac{\langle\xi^2f,\nu_{\mathrm{ad}}\rangle}{\|\xi f\|^2}(p)
=\frac{\det(\xi f,\eta^3f,\xi^2f)}
{\|\xi f\times\eta^3f\|\,\|\xi f\|^2}(p).
\label{eq:signed-kappanu}
\end{equation}
\end{definition}
Since this is the limiting normal curvature with 
the uniquely determined normal $\nu_{\mathrm{ad}}$, 
it is independent of the POAP $(\xi,\eta)$.

\begin{definition}
\label{def:singular-curvature}
Let $\gamma$ be a parametrization of $S(f)$ 
passing through 
a $3$-type edge singular point $p=\gamma(0)$ so that 
$\gamma'$ is a positive multiple of $\xi$, 
and set $\hat\gamma=f\circ\gamma$.
The \emph{adapted singular curvature} of $f$ at $p$ is
\begin{equation}
\tilde\kappa_s(p)
:=\frac{\det(\hat\gamma'(0),\hat\gamma''(0),\nu_{\mathrm{ad}}(p))}
{\|\hat\gamma'(0)\|^3}.
\label{eq:singular-curvature-def}
\end{equation}
\end{definition}
This does not depend on the positive parametrization of the singular curve.
Its sign uses the chosen null orientation, 
in addition to the adapted normal.

\subsection{Modified $(3,5)$-cuspidal curvature}
\label{sec:modified-35-curvature}

To extend the notion of $(3,5)$-cuspidal curvature without assuming
that $\omega_{3,4}$ vanishes identically along the singular curve,
we introduce the following curvature.

\begin{definition}
\label{def:omega35hat}
Let $f : U \to \R^3$ be a frontal 
having a $3$-type edge at $p$.
For a positively oriented admissible pair $(\xi,\eta)$, 
the \emph{modified $(3,5)$-cuspidal curvature}
of $f$ at $p$ is defined as
\begin{equation}\label{eq:omega35hat}
\hat\omega_{3,5}(p) := \omega_{3,5}(p) - \frac{5}{3}\Gamma(p)\omega_{3,4}(p)
\qquad
\left(\Gamma:=
\frac{\|\xi f\|^{1/3}\det(\xi f,\eta^4 f,\nu_{\mathrm{ad}})}
     {\|\xi f\times\eta^3 f\|^{4/3}}
\right).
\end{equation}
\end{definition}

\begin{proposition}
\label{prop:omega35hat-invariant}
The modified $(3,5)$-cuspidal curvature $\hat\omega_{3,5}$ is independent of 
the choice of positively oriented admissible pair $(\xi,\eta)$
such that $\eta$ represents the chosen null orientation.
\end{proposition}

\begin{proof}
Let $(\xi,\eta)$ and $(\tilde\xi,\tilde\eta)$ be two such pairs.
Along $S(f)$, the field $\tilde\eta$ is a positive multiple of $\eta$.
Since $\xi$ and $\tilde\xi$ are tangent to $S(f)$ and both pairs are
positively oriented, we also have $\tilde\xi=c\xi$ along $S(f)$ for
some positive function $c$. By homogeneity, replacing $\xi f$ by
$c\,\xi f$ leaves $\Gamma$ and both terms in \eqref{eq:omega35hat}
unchanged. We may therefore keep $\xi$ fixed.

Choose local coordinates $(u,v)$ with $S(f)=\{v=0\}$ and
$\eta=\partial_v$, taking $u$ so that $\xi=\partial_u$ along $v=0$.
Write $\tilde\eta=A\partial_u+B\partial_v$. Along $v=0$, we have
$A=0$ and $B>0$. Since $f_v=f_{vv}=0$ there, admissibility gives
\[
0=\tilde\eta^2 f=B A_v f_u.
\]
As $f_u\ne0$, it follows that $A_v=0$ along $v=0$. Thus, after
shrinking the neighborhood, we can write
\[
\tilde\eta=h\bigl(\partial_v+v^2a\partial_u\bigr)
\]
for smooth functions $a$ and $h$ with $h>0$.

First set $\bar\eta=\partial_v+v^2a\partial_u$. Direct differentiation
gives, along $v=0$,
\[
\bar\eta^j f-\eta^j f
=\partial_v^{\,j-1}(v^2a)\,\xi f
\qquad (j=3,4,5).
\]
Thus each difference is a multiple of $\xi f$. Adding such multiples
leaves $\xi f\times\eta^3 f$ and the determinants in the formulas for
$\Gamma$, $\omega_{3,4}$, and $\hat\omega_{3,5}$ unchanged.

It remains to consider a positive rescaling $\eta\mapsto h\eta$.
Since $\eta f=\eta^2 f=0$ along $S(f)$, we have
\[
\begin{aligned}
(h\eta)^3 f &= h^3\eta^3 f,\\
(h\eta)^4 f &= h^4\eta^4 f+6h^3(\eta h)\eta^3 f,\\
(h\eta)^5 f &= h^5\eta^5 f+10h^4(\eta h)\eta^4 f+b\,\eta^3 f
\end{aligned}
\]
there for some smooth function $b$. 
Since $(h\eta)^3 f=h^3\eta^3 f$,
the term $b\,\eta^3 f$ contributes zero to the determinant defining
$\omega_{3,5}$ in \eqref{eq:omega34}.
Set
\[
q:=\frac{\eta h}{h}
   \left(\frac{\|\xi f\|}{\|\xi f\times\eta^3 f\|}\right)^{1/3}.
\]
Using $\det(\xi f,\eta^3 f,\nu_{\mathrm{ad}})
=\|\xi f\times\eta^3 f\|$, we find that $\Gamma$ changes by $6q$.
By \eqref{eq:omega34}, $\omega_{3,4}$ is unchanged, and the first
term in \eqref{eq:omega35hat} changes by $10q\omega_{3,4}$.
Hence the total change in $\hat\omega_{3,5}$ is
$(10-5\cdot6/3)q\omega_{3,4}=0$.
\end{proof}

\subsection{Characteristic curvatures}
\label{sec:characteristic-curvatures}

We now introduce two invariants that play a central role 
in the intrinsic geometry of $3$-type edges.

\begin{definition}
\label{def:beta-delta}
Let $f : \Sigma \to \R^3$ be a frontal 
having a $3$-type edge at $p$.
The quantities
\[
\kappa_{3,4}(p):=\tilde\kappa_\nu(p)\omega_{3,4}(p),\qquad
\kappa_{3,5}(p):=\tilde\kappa_\nu(p)\hat\omega_{3,5}(p)
-\frac23\tilde\kappa_s(p)\omega_{3,4}(p)^{2}
\]
are called the \emph{$(3,4)$-characteristic curvature} 
and the \emph{$(3,5)$-characteristic curvature}
of $f$ at $p$, respectively.
\end{definition}

For the fixed orientations, these quantities 
are independent of the choice
of positively oriented admissible pair 
whose null field represents the chosen null orientation.
Their intrinsicity is proved below.

\begin{remark}
\label{rem:kappa35-broader-class}
If $\omega_{3,4}\equiv0$ along the singular curve near the point under consideration, then $\hat\omega_{3,5}=\omega_{3,5}$ and, with the same null orientation,
$\kappa_{3,5}=\tilde\kappa_\nu\omega_{3,5}$
holds.
The $(3,5)$-characteristic curvature $\kappa_{3,5}$ is defined without this vanishing assumption.
Thus it provides intrinsic information corresponding to $\omega_{3,5}$ for a broader class of $3$-type edges.
\end{remark}

\begin{proposition}
\label{prop:curvature-orientations}
If the source orientation is reversed while the null orientation is kept
fixed, then $\tilde\kappa_s$, $\kappa_{3,4}$, and $\kappa_{3,5}$ remain
unchanged.
If the null orientation is reversed while the source orientation is kept
fixed, then $\kappa_{3,4}$ remains unchanged and both $\tilde\kappa_s$
and $\kappa_{3,5}$ change sign.
\end{proposition}

\begin{proof}
For source reversal, replace $(\xi,\eta)$ by $(-\xi,\eta)$.
Then $\nu_{\mathrm{ad}}$, $\tilde\kappa_\nu$, $\omega_{3,4}$, 
and $\hat\omega_{3,5}$ change sign.
The orientation of $\gamma$ also reverses, 
so $\tilde\kappa_s$ is unchanged.
For null reversal, replace $(\xi,\eta)$ by $(-\xi,-\eta)$.
Then $\nu_{\mathrm{ad}}$, $\tilde\kappa_\nu$, and $\omega_{3,4}$ are unchanged, 
while $\tilde\kappa_s$ and $\hat\omega_{3,5}$ change sign.
The assertions follow from the definitions.
\end{proof}

\begin{theorem}
\label{prop:beta-delta-intrinsic}
Let $f: \Sigma \to \R^3$ be a frontal having a $3$-type edge at $p$.
Then the adapted singular curvature $\tilde\kappa_s$ and the characteristic
curvatures $\kappa_{3,4}$ and $\kappa_{3,5}$ are intrinsic invariants.
More precisely, the first fundamental form of $f$ determines
$\kappa_{3,4}(p)$. 
Together with a choice of null orientation along $S(f)$, 
it also determines $\tilde\kappa_s(p)$ and $\kappa_{3,5}(p)$.
\end{theorem}

We prove the theorem by expressing these curvatures in terms of the metric 
coefficients in a normalized adapted coordinate system.

\subsection{Normalized adapted coordinate systems}
\label{sec:degree2-nacs}
We construct a normalized adapted coordinate system and 
compute the metric derivatives needed 
for the intrinsicity theorem (Theorem~\ref{prop:beta-delta-intrinsic}).

\begin{definition}
\label{def:nacs}
Let $p$ be a singular point of a frontal $f:\Sigma\to\mathbb R^3$.
A coordinate system $(U;x,y)$ centered at $p$ 
is called a \emph{normalized adapted coordinate system} (NACS) 
if $S(f)\cap U=\{y=0\}$ and
\[
f_y(x,0)=f_{yy}(x,0)=\mathbf0,\qquad
\|f_x(x,0)\|=\|f_{y^3}(x,0)\|=1,\qquad
\langle f_x,f_y\rangle\equiv0.
\]
\end{definition}

We note that, if a frontal $f$ admits a NACS,
Fact~\ref{fact:criterion-m-type-edge} implies that 
every singular point of $f$ in $U$ is a $3$-type edge.

We choose $(x,y)$ positively oriented, with $\partial_y$ pointing 
in the fixed null direction.
Write the first fundamental form as 
$\hat E\,dx^2+2\hat F\,dx\,dy+\hat G\,dy^2$.
The NACS conditions are equivalent to the following metric conditions:
\begin{align}
\hat E(x,0)&=1,\qquad \hat F\equiv0,
\label{eq:nacs-EF}\\
\hat G(x,0)&=\hat G_y(x,0)=\hat G_{yy}(x,0)=\hat G_{y^3}(x,0)=0,
\qquad \hat G_{y^4}(x,0)=6.
\label{eq:nacs-G4}
\end{align}
Indeed, $\hat G=\hat G_{yy}=0$ on $y=0$ gives $f_y=f_{yy}=\mathbf0$, and then
$\hat G_{y^4}=6\|f_{y^3}\|^2$.
Also, $\hat F\equiv0$ gives $\langle f_x,f_{y^3}\rangle=0$ there.
The converse follows by differentiation.

This normalization is analogous to the normalized strongly adapted
coordinates at $A_2$-points of Kossowski metrics in
\cite[Proposition~2.25]{HHNSUY}.

\begin{proposition}
\label{prop:nacs-existence}
For a frontal $f:\Sigma\to \R^3$ having a $3$-type edge at $p$,
there exists a NACS near $p$.
Moreover, for a given orientation of $\Sigma$ and a null orientation,
the NACS can be chosen to agree with those orientations.
\end{proposition}

\begin{proof}
Integrate an admissible null vector field and parametrize the singular image by arc length.
This gives positively oriented coordinates $(s,t)$, 
with $\partial_t$ in the chosen null direction, such that
\[
S(f)=\{t=0\},\quad f_t=f_{tt}=\mathbf0,\quad
\|f_s\|=1,\quad \operatorname{rank}(f_s,f_{t^3})=2
\quad\text{on }t=0.
\]
Set
\[
a(s):=\frac16\langle f_s(s,0),f_{t^3}(s,0)\rangle,\qquad
r(s):=\|f_{t^3}(s,0)-6a(s)f_s(s,0)\|^{1/3}>0.
\]
The change $u=s+a(s)t^3$, $v=r(s)t$ is a local diffeomorphism preserving both orientations.
Along $v=0$, the chain rule gives
\[
f_v=f_{vv}=\mathbf0,\qquad
f_u=f_s,\qquad f_{v^3}=r^{-3}(f_{t^3}-6af_s).
\]
Thus $f_u$ and $f_{v^3}$ are orthonormal there.
Writing the metric as $E\,du^2+2F\,du\,dv+G\,dv^2$, we obtain smooth functions $A,B$ such that
\begin{equation}
E(u,0)=1,\qquad F=v^3A,\qquad G=v^4B,\qquad B(u,0)=\frac14.
\label{eq:acs-factor}
\end{equation}
Set $y=v$ and solve
\[
x_v-\frac FE x_u=0,\qquad x(u,0)=u.
\]
The initial curve is noncharacteristic, so a smooth local solution exists.
Since $x_u(u,0)=1$, this gives coordinates $(x,y)$ with the same orientations.
Transformation of the metric gives
\[
\hat E(x,0)=1,\qquad
\hat F=\frac{-Ex_v+Fx_u}{x_u^2}=0,\qquad
\hat G=G-\frac{F^2}{E}=v^4B-\frac{v^6A^2}{E}.
\]
Hence \eqref{eq:nacs-EF} and \eqref{eq:nacs-G4} hold, and $(x,y)$ is a NACS.
\end{proof}

For the rest of this section, set
\[
E_j(x):=\hat E_{y^j}(x,0),\qquad G_j(x):=\hat G_{y^j}(x,0).
\]
By \eqref{eq:nacs-EF} and \eqref{eq:nacs-G4},
$E_0(x)=1$,
$G_k(x)=0$ for $k=0,1,2,3$
and $G_4(x)=6$.
The next lemma gives the Taylor expansions used in
Lemma~\ref{lem:K-expansion} to compute Gaussian curvature.

\begin{lemma}
\label{lem:nacs-expansion}
In a NACS, $E_1=E_2=0$ and
\begin{align}
\hat E(x,y)&=1+\frac{E_3(x)}6y^3+\frac{E_4(x)}{24}y^4
+\frac{E_5(x)}{120}y^5+O(y^6),
\label{eq:E-expansion}\\
\hat G(x,y)&=\frac14y^4+\frac{G_5(x)}{120}y^5
+\frac{G_6(x)}{720}y^6+O(y^7),
\label{eq:G-expansion}
\end{align}
where $O(y^m)$ denotes $y^m h(x,y)$ with a smooth function $h$.
\end{lemma}

\begin{proof}
Write $f_y=y^2\varphi$ with $\varphi$ smooth.
Then $\hat E_y=2\langle f_x,f_{xy}\rangle=O(y^2)$.
Taylor's formula and \eqref{eq:nacs-EF}--\eqref{eq:nacs-G4} give the assertions.
\end{proof}

The next lemma expresses the metric derivatives in terms of derivatives of $f$.
It is used in Lemma~\ref{lem:ks-formula} to derive the metric formulas for the three curvatures.

\begin{lemma}
\label{lem:metric-jets}
In a NACS, the following identities hold along $y=0$:
\begin{align}
E_j&=-2\langle f_{xx},f_{y^j}\rangle\quad(j=3,4,5),
\label{eq:metric-E-jets}\\
G_5&=20\langle f_{y^3},f_{y^4}\rangle,\qquad
G_6=30\langle f_{y^3},f_{y^5}\rangle+20\|f_{y^4}\|^2.
\label{eq:metric-G-jets}
\end{align}
Also, $\langle f_x,f_{xx}\rangle=\langle f_x,f_{y^j}\rangle=0$ for $j=3,4,5$.
\end{lemma}

\begin{proof}
Differentiating $\hat F=0$ in $x$ gives
\[
\hat E_y=2\langle f_x,f_{xy}\rangle=-2\langle f_{xx},f_y\rangle.
\]
Since $f_y=y^2\varphi$, we have $f_{xxy}=y^2\varphi_{xx}$.
Differentiating the formula for $\hat E_y$ two, 
three, and four times gives \eqref{eq:metric-E-jets}.
Repeated differentiation of $\hat G=\langle f_y,f_y\rangle$ gives \eqref{eq:metric-G-jets}.
Finally, differentiate $\hat E(x,0)=1$ in $x$ and $\hat F=0$ two, three, and four times in $y$.
Using $f_{xy}=O(y^2)$ gives the last identities.
\end{proof}

We now express the invariants, 
$\tilde\kappa_s$, $\kappa_{3,4}$ and $\kappa_{3,5}$, 
in a NACS.

\begin{lemma}
\label{lem:ks-formula}
In a NACS compatible with the chosen source and null orientations, the following identities hold along $y=0$:
\begin{align}
\tilde\kappa_s&=\langle f_{xx},f_{y^3}\rangle=-\frac12E_3,
\label{eq:ks-formula}\\
\kappa_{3,4}&=-\frac12E_4+\frac{G_5E_3}{40},
\label{eq:beta-def}\\
\kappa_{3,5}&=-\frac12E_5+\frac{G_5E_4}{24}
-\left(\frac{7G_5^2}{2400}-\frac{G_6}{60}\right)E_3.
\label{eq:delta-def}
\end{align}
\end{lemma}

\begin{proof}
All quantities are evaluated on $y=0$.
Take $\xi=\partial_x$ and $\eta=\partial_y$.
The vectors $\xi f=f_x$, $\eta^3f=f_{y^3}$, and 
$\nu_{\mathrm{ad}}=\xi f\times \eta^3f$ form an orthonormal frame.
For $\gamma(x)=(x,0)$, the definition of singular curvature gives
$\tilde\kappa_s=\langle f_{xx},\eta^3f\rangle$.
By Lemma~\ref{lem:metric-jets}, 
$f_{xx}$, $\eta^4f=f_{y^4}$, and $\eta^5f=f_{y^5}$ 
are orthogonal to $\xi f$.
Thus, for some scalar functions $a,b$,
\[
f_{xx}=\tilde\kappa_s\eta^3f+\tilde\kappa_\nu\nu_{\mathrm{ad}},\qquad
\eta^4f=a\eta^3f+\omega_{3,4}\nu_{\mathrm{ad}},\qquad
\eta^5f=b\eta^3f+\omega_{3,5}\nu_{\mathrm{ad}}.
\]
Lemma~\ref{lem:metric-jets} now gives
\[
\begin{gathered}
E_3=-2\tilde\kappa_s,\qquad
E_4=-2(a\tilde\kappa_s+\tilde\kappa_\nu\omega_{3,4}),\qquad
E_5=-2(b\tilde\kappa_s+\tilde\kappa_\nu\omega_{3,5}),\\
G_5=20a,\qquad G_6=30b+20(a^2+\omega_{3,4}^{\,2}).
\end{gathered}
\]
Since $\Gamma=a$, we also have
$\hat\omega_{3,5}=\omega_{3,5}-(5/3)a\omega_{3,4}$.
Substitution into Definitions~\ref{def:singular-curvature}
and \ref{def:beta-delta}
proves \eqref{eq:ks-formula}--\eqref{eq:delta-def}.
\end{proof}

\begin{proof}[Proof of Theorem~\ref{prop:beta-delta-intrinsic}]
Let two frontals with $3$-type edges be locally isometric.
Identify their source neighborhoods by the isometry and transport the source and null orientations.
Choose a compatible NACS for the first frontal.
The equivalent metric conditions \eqref{eq:nacs-EF} and \eqref{eq:nacs-G4} 
show that these coordinates are also a NACS for the second frontal.
Their metric coefficients, and hence the values of $E_j$ and $G_j$, agree.
Lemma~\ref{lem:ks-formula} proves equality of the three curvatures.
By Proposition~\ref{prop:curvature-orientations}, the source orientation 
does not affect these values, while null reversal changes the signs of 
$\tilde\kappa_s$ and $\kappa_{3,5}$ and preserves $\kappa_{3,4}$.
This proves the theorem.
\end{proof}

\section{Proofs of the main results}
\label{sec:criteria}
\label{sec:main-proofs}
In this section, 
we characterize $3$-type edges intrinsically and 
prove Theorems~\ref{thm:intro_A}, \ref{thm:intro_B}, \ref{thm:intro_D}
and Corollary~\ref{cor:C}.

\subsection{Degeneracy order and intrinsicity}
\label{sec:introduce_deg_n}
To characterize $m$-type edges intrinsically,
we introduce degeneracy order and the first-kind condition. 

For a frontal $f$ with local unit normal $\nu$, write
$\lambda=\det(f_u,f_v,\nu)$ for its signed area density.

\begin{definition}\label{def:non-deg}\label{def:degree-n}
Let $f:\Sigma\to \R^3$ be a frontal
and $p\in \Sigma$ be a rank one singular point.
For a positive integer $n$, we say that $p$ has \emph{degeneracy order $n$} if
\[
\lambda=\alpha\hat\lambda^{\,n},
\qquad d\hat\lambda(p)\ne0,\qquad \alpha(p)\ne0,
\]
for smooth functions $\hat\lambda,\alpha$.
Order $1$ is the usual \emph{non-degeneracy} condition $d\lambda(p)\ne0$.
\end{definition}
After shrinking the neighborhood, 
the implicit function theorem yields that
$S(f)=\{\hat\lambda=0\}$ is a regular curve.
By Appendix~\ref{app:proof_of_deg_n},
we have the following:

\begin{proposition}\label{prop:A-invariance-degree}
Degeneracy order is preserved under $\mathcal A$-equivalence.
\end{proposition}

Degeneracy order is also intrinsic among frontals.
Indeed, choose coordinates with $\lambda=v^n\alpha$ and $\alpha\ne0$.
For a locally isometric frontal $\bar f$, identify the domains by the isometry.
Since $\lambda^2=EG-F^2$, its density satisfies
$\bar\lambda^{\,2}=v^{2n}\alpha^2$.
Consequently, $\bar\lambda_{v^j}(u,0)=0$ for $j<n$.
Repeated smooth division gives
$\bar\lambda=v^n\bar\alpha$ with $\bar\alpha^{\,2}=\alpha^2\ne0$.
The first-kind condition is intrinsic as well, since the metric determines both $S(f)$ and the null direction.

\begin{proposition}\label{prop:3-type_edge_intrinsic}
For $m\ge2$, a rank one singular point of a frontal is an $m$-type edge if and only if it is of the first kind and has degeneracy order $m-1$.
\end{proposition}
\begin{proof}
Suppose the latter conditions hold.
Choose coordinates with $S(f)=\{v=0\}$, $f_v(u,0)=0$, and $E=\|f_u\|^2>0$.
Absorbing a nonvanishing factor into $\alpha$, write $\lambda=v^{m-1}\alpha$.
Set $\xi=\partial_u$ and $\eta=\partial_v-(F/E)\partial_u$.
Then $\eta$ is null along $S(f)$, $\eta v=1$, and
\begin{equation}\label{eq:degree2-null-norm}
\langle f_u,\eta f\rangle=0,\qquad
\|\eta f\|^2=\frac{\lambda^2}{E}
=v^{2m-2}\frac{\alpha^2}{E}.
\end{equation}
Thus $(\eta f)_{v^j}(u,0)=0$ for $j<m-1$.
Smooth division gives
\begin{equation}\label{eq:prop39-eta-factor}
\eta f=v^{m-1}\psi,\qquad
\|\psi\|^2=\alpha^2/E,\qquad \langle f_u,\psi\rangle=0.
\end{equation}
Hence $\eta^j f=0$ on $S(f)$ for $1\le j<m$, while
$\eta^m f(p)=(m-1)!\psi(p)$ is nonzero and independent of $\xi f(p)$.
The criterion in \cite[Proposition~2.2]{MSST} proves that $f$ is an $m$-type edge.

Conversely, the model $g(u,v)=(u,v^m,v^{m+1}\rho(u,v))$ has singular set $\{v=0\}$ transverse to its null direction.
Moreover,
$g_u\times g_v=v^{m-1}\psi$ with $\psi(0,0)=(0,0,m)$.
Using the normal $\psi/\|\psi\|$ gives $\lambda=v^{m-1}\|\psi\|$.
Both the first-kind condition and degeneracy order are preserved under $\mathcal A$-equivalence, proving the converse.
\end{proof}

\begin{figure}[!htb]

\centering
\includegraphics[
width=0.35\linewidth,
keepaspectratio,
trim=70 50 25 85,
clip
]{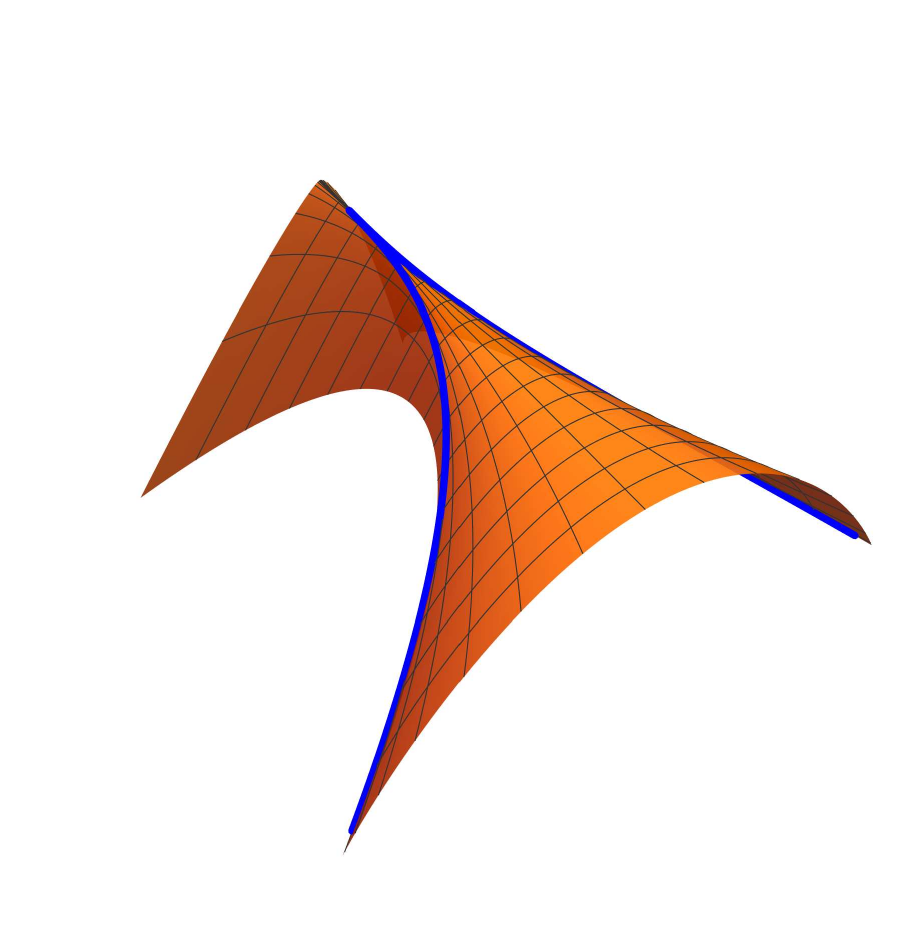}
\caption{A singular point of degeneracy order $2$ that is not of the first kind.
The singular set is $S(f)=\{u=v^2/2\}$, and its image is shown in blue.}
\label{fig:intro-deg2-nonfirst}
\end{figure}

\begin{remark}\label{rem:deg2-second-kind}
The first-kind condition in Proposition~\ref{prop:3-type_edge_intrinsic} cannot be omitted.
A singular point of degeneracy order $n$ may be of the second kind.
For example, consider
\[
f(u,v)=\left(
u,
u^2v-\frac{uv^3}{3}+\frac{v^5}{20},
\frac{12u^2v^2-6uv^4+v^6}{12}
\right).
\]
Set $a=u-v^2/2$ and $\psi=(2uv^2-v^4/6,-2v,1)$.
Since $f_u\times f_v=a^2\psi$, the field $\nu=\psi/\|\psi\|$ is a smooth unit normal and $\lambda=a^2\|\psi\|$.
Thus every point of $S(f)=\{u=v^2/2\}$ has degeneracy order $2$.
At the origin, both $T_0S(f)$ and $\ker(df)_0$ are spanned by $\partial_v$.
Hence the origin is of the second kind.
See Figure~\ref{fig:intro-deg2-nonfirst}.
\end{remark}

\subsection{Proof of Theorem~\ref{thm:intro_A}}
We recognize $(3,4)$-cuspidal edges by the front condition and 
use $\kappa_{3,4}$ to determine their local shape.

The following theorem gives the analogue for $(3,4)$-cuspidal edges of
the recognition criterion for ordinary cuspidal edges given in
\cite[Proposition~1.3]{KRSUY}.
The proof is given in Appendix~\ref{app:proof_of_34_cusp}.

\begin{theorem}[Recognition criterion for $(3,4)$-cuspidal edges]
\label{thm:34-deg2-front}
Let $f:\Sigma\to \R^3$ be a front 
and $p$ a singular point of degeneracy order $2$.
Then, $f$ has a $(3,4)$-cuspidal edge at $p$ if and only if $p$ is of the first kind.
\end{theorem}

For $3$-type edges, we use the terms \emph{convex} and
\emph{saddle-shaped} in the following sense.

\begin{definition}\label{def:convex-saddle}
Let $f:\Sigma\to\mathbb R^3$ be a frontal with a $3$-type edge at $p$.
Let $\nu$ be a unit normal field along $f$, and let
\[
LT_p:=f(p)+\nu(p)^\perp
\]
denote the affine limiting tangent plane of $f$ at $p$.
The frontal is \emph{convex} at $p$ if, for some neighborhood $V$ of $p$,
$f(V)\cap LT_p=\{f(p)\}$ and $f(V)\setminus\{f(p)\}$ lies on one side of $LT_p$.
It is \emph{saddle-shaped} if the image of every neighborhood of $p$ 
meets both sides of $LT_p$.
\end{definition}

\begin{proof}[Proof of Theorem~\ref{thm:intro_A}]
Proposition~\ref{prop:generic} characterizes genericity by
$\tilde\kappa_\nu\ne0$, and Fact~\ref{fact:front-omega34}
characterizes the front condition by $\omega_{3,4}\ne0$.
Since a $3$-type edge is of the first kind with degeneracy order $2$,
Theorem~\ref{thm:34-deg2-front} proves (1).

For (2), take a positively oriented NACS $(x,y)$ centered at $p$ and set
$\nu(x,0)=f_x\times f_{y^3}$.
Then
\[
\tilde\kappa_\nu=\langle f_{xx},\nu\rangle,
\qquad
\omega_{3,4}=\langle f_{y^4},\nu\rangle
\]
along $y=0$.
Set $h(x,y)=\langle f(x,y)-f(p),\nu(p)\rangle$.
The NACS conditions give
$h(p)=h_x(p)=h_{y^3}(p)=0$ and $h_y(x,0)=h_{yy}(x,0)=0$.
Taylor's formula and smooth division yield
\begin{equation}\label{eq:beta-shape-height}
h(x,y)=x^2B(x)+xy^3C(x)+y^4D(x,y),
\end{equation}
where $B(0)=h_{xx}(p)/2$ and $D(0,0)=h_{y^4}(p)/24$.
Consequently, we have
\[
\kappa_{3,4}(p)=48B(0)D(0,0).
\]
If $\kappa_{3,4}(p)>0$, choose their common sign $\sigma$ and constants $c>0$, 
$M\ge0$ so that
$\sigma B,\sigma D\ge2c$ and $|C|\le M$ near $p$.
The mixed term satisfies
\[
|xy^3C(x)|\le cx^2+\frac{M^2}{4c}y^6.
\]
Shrinking the neighborhood so that $M^2y^2/(4c)\le c$ gives
$\sigma h(x,y)\ge c(x^2+y^4)>0$ away from $p$, proving convexity.
If $\kappa_{3,4}(p)<0$, the restrictions
$h(x,0)=x^2B(x)$ and $h(0,y)=y^4D(0,y)$ have opposite signs at 
arbitrarily small nonzero arguments, proving saddle-shapedness.
\end{proof}

\begin{example}\label{ex:convex-saddle-34}
The two frontals
$f_\pm(u,v)=(u,v^3/6,u^2/2\pm v^4/24)$ 
have $3$-type edge singular points along $v=0$.
Since $\kappa_{3,4}(u)=\pm(1+u^2)^{-2}$,
Theorem~\ref{thm:intro_A} yields that 
the singularities of $f_\pm$
are generic $(3,4)$-cuspidal edges.
Moreover, $f_+$ is convex and $f_-$ is saddle-shaped.
See Figure~\ref{fig:example_beta_sign}.
\end{example}

\begin{remark}\label{rem:singular-curvature-shape}
For cuspidal edges, the relationship between the sign of the singular curvature 
$\kappa_s$ and the local shape is known \cite[Corollary~1.18]{SUY_annals}.
In contrast, Theorem~\ref{thm:beta-shape} determines the local shape of 
a generic $(3,4)$-cuspidal edge by the sign of the intrinsic invariant $\kappa_{3,4}$.
\end{remark}

\subsection{Proofs of Theorem~\ref{thm:intro_B} and Corollary~\ref{cor:C}}
\label{sec:K_bounded}
We use the expansion of $y^2K$ to characterize the local boundedness of $K$.
For $(3,4)$-cuspidal edges, this also characterizes straight singular set images.

In a NACS, write the metric as $E\,dx^2+G\,dy^2$ and use
$E_j(x):=E_{y^j}(x,0)$ and $G_j(x):=G_{y^j}(x,0)$.
On the regular set, we have
\begin{equation}\label{eq:K-orthogonal}
K=\frac{E_yG_y+G_x^2}{4EG^2}
+\frac{E_xG_x+E_y^2}{4E^2G}
-\frac{E_{yy}+G_{xx}}{2EG}.
\end{equation}

The next lemma gives the curvature expansion needed in the proof of Theorem~\ref{thm:intro_B}.
\begin{lemma}\label{lem:K-expansion}
The function $\tilde K=y^2K$, initially defined for $y\ne0$,
extends smoothly across the singular curve, with expansion
\begin{equation}\label{eq:K-expansion}
\tilde K(x,y)
=\frac{2\kappa_{3,4}(x)}3+
\left(\frac{\kappa_{3,5}(x)}3-\frac{G_5(x)\kappa_{3,4}(x)}{180}\right)y
+O(y^2).
\end{equation}
The remainder is smooth.
\end{lemma}
\begin{proof}
Lemma~\ref{lem:nacs-expansion} and smooth division give
$E_y=y^2a$ and $G=y^4g$, where $a,g$ are smooth,
$g(x,0)=1/4$, and $E,g>0$ after restriction.
Since $E_yG_y-2GE_{yy}=y^6(ag_y-2ga_y)$, formula
\eqref{eq:K-orthogonal} becomes
\[
y^2K=\frac{ag_y-2ga_y}{4Eg^2}+y^2H\qquad
\left(
H:=\frac{g_x^2}{4Eg^2}
+\frac{E_xg_x+a^2}{4E^2g}
-\frac{g_{xx}}{2Eg}
\right).
\]
To find the constant and linear terms, substitute
\[
a=\frac{E_3}{2}+\frac{E_4}{6}y+\frac{E_5}{24}y^2+O(y^3),
\qquad
g=\frac14+\frac{G_5}{120}y+\frac{G_6}{720}y^2+O(y^3).
\]
Using $E=1+O(y^3)$ and the metric formulas
\eqref{eq:beta-def}--\eqref{eq:delta-def} gives
\eqref{eq:K-expansion}.
\end{proof}

\begin{proof}[Proof of Theorem~\ref{thm:intro_B}]
Taylor's formula in Lemma~\ref{lem:K-expansion} gives a smooth $k$ with
\[
K(x,y)=\frac{2\kappa_{3,4}(x)}{3y^2}
+\frac{\kappa_{3,5}(x)/3-G_5(x)\kappa_{3,4}(x)/180}{y}
+k(x,y),\qquad y\ne0.
\]
Suppose that $K$ is bounded on the regular set of a coordinate neighborhood.
For each $x$, let $y\to0$, first in $y^2K$ and then in $yK$.
We obtain $\kappa_{3,4}(x)=\kappa_{3,5}(x)=0$.
Thus (1) implies (2).
Conversely, under (2), the singular terms vanish and $K=k$ on the regular set.
This gives a smooth extension, which is bounded on a smaller neighborhood with compact closure.
Hence (2) implies (1).
\end{proof}

\begin{example}[A parallel surface of an ellipsoid]\label{ex:ellipsoid-parallel}
Set $q:=(1+3\sin^2v)^{-1/2}$ and consider
\[
f_{\rm ell}(u,v)=(2\cos v\cos u,2\cos v\sin u,\sin v),\qquad
\nu(u,v)=q(\cos v\cos u,\cos v\sin u,2\sin v).
\]
For the inward parallel family $f_t=f_{\rm ell}-t\nu$, the two factors
of the differential are $1-2tq^3$ and $1-tq/2$.
Since $1\le q^{-1}\le2$, the first singular distance is $t=1/2$.
For $1/2<t<2$, singular points satisfy $q^3=1/(2t)$ with $q_v\ne0$.
They are non-degenerate points of the first kind and hence ordinary
cuspidal edges \cite[Proposition~1.3]{KRSUY}.
The inward parallel surface $f:=f_{\rm ell}-\nu/2$
is written as
\[
f(u,v)=(r(v)\cos u,r(v)\sin u,z(v))
\qquad
\left(
r:=\cos v\left(2-\frac{q}{2}\right),\quad
z:=\sin v\left(1-q\right)
\right).
\]
Since $f_v=(1-q^{3})(f_{\rm ell})_v$ and
\[
\lambda=\frac{r}{q}(1-q^{3})=\frac{27}{4}v^2+O(v^4),
\]
the equator consists of first-kind points of degeneracy order $2$.
Fix $p=(0,0)$.
For the positively oriented pair $(\partial_u,\partial_v)$, the definitions give
\[
\tilde\kappa_\nu(p)=-\frac23,
\qquad \omega_{3,4}(p)=-2\sqrt[3]{3},
\qquad \kappa_{3,4}(p)=\frac4{3^{2/3}}>0.
\]
By Theorem~\ref{thm:intro_A} and rotational symmetry, 
$f$ has a generic $(3,4)$-cuspidal edge and is convex
at every point of the equator.
On the regular set,
\[
K=\frac{q^4}{(1-q^{3})(1-q/4)}
=\frac8{27v^2}+O(1),
\]
in agreement with Theorem~\ref{thm:intro_B}.
\end{example}

\begin{proof}[Proof of Corollary~\ref{cor:C}]
Take a positively oriented NACS $(x,y)$ and choose
$\nu=f_x\times f_{y^3}$ along $y=0$.
By Fact~\ref{fact:front-omega34}, $\omega_{3,4}$ is nonzero on the singular curve near $p$.
Theorem~\ref{thm:intro_B} and Definition~\ref{def:beta-delta} therefore show that $K$ is locally bounded if and only if $\tilde\kappa_\nu=\tilde\kappa_s=0$ along that curve.
Since $x\mapsto f(x,0)$ has unit speed, the NACS conditions give
\[
f_{xx}=\tilde\kappa_s f_{y^3}+\tilde\kappa_\nu\nu
\qquad\text{on }y=0.
\]
Thus the two curvatures vanish exactly when $f_{xx}=0$ there, or equivalently, 
when the singular set image is locally contained in an affine straight line.
\end{proof}

\begin{example}\label{ex:K-bounded}
The standard $(3,4)$-cuspidal edge 
$f^{\rm std}_{3,4}(u,v)=(v^3,v^4,u)$
is flat (see Figure~\ref{fig:34_cusp_35_cusp}, left).
Its singular set image is a straight line.
The following helicoidal surface (cf.\ \cite[Example~3]{NSST})
\[
f_{\rm hel}(u,v):=(u, v^3\cos(u-v),v^3\sin(u-v))
\]
has $(3,4)$-cuspidal edges along $v=0$.
Its singular set image is also a straight line.
The Gaussian curvature $K$ is bounded and $\lim_{v\to 0}K(u,v)=-1$.
\end{example}

\subsection{Proof of Theorem~\ref{thm:intro_D}}
\label{sec:proof_of_CD}
We give an intrinsic criterion for generic $(3,5)$-cuspidal edges and use it to prove preservation under local isometries.

\begin{theorem}[Recognition criterion for $(3,5)$-cuspidal edges]
\label{thm:35-deg2-frontal}
Let $f:\Sigma\to \R^3$ be a frontal
and $p$ a singular point of degeneracy order $2$.
Then, $f$ has a $(3,5)$-cuspidal edge at $p$ if and only if 
$p$ is of the first kind, 
$f$ is not a front at any point of the singular set near $p$, 
and
\[
\det(\xi f,\eta^3f,\eta^5f)(p)\ne0.
\]
Here $(\xi,\eta)$ satisfies the conditions in Fact~\ref{fact:criterion-m-type-edge}.
\end{theorem}

The non-front condition is required along the singular curve near $p$.
The proof is given in Appendix~\ref{app:proof_of_35_cusp}.

By the recognition criterion for $(3,5)$-cuspidal edges 
(Theorem~\ref{thm:35-deg2-frontal}),
we obtain the following:

\begin{theorem}\label{thm:intrinsic-criteria}
Let $f$ have a $3$-type edge at a generic point $p$.
Then $f$ has a $(3,5)$-cuspidal edge at $p$ if and only if
$\kappa_{3,4}$ vanishes along the singular curve near $p$ and
$\kappa_{3,5}(p)\ne0$.
\end{theorem}

\begin{proof}
By Proposition~\ref{prop:generic} and continuity, 
$\tilde\kappa_\nu$ is nonzero along $S(f)$ near $p$.
By Definition~\ref{def:beta-delta}, 
$\kappa_{3,4}$ vanishes identically along $S(f)$ near $p$
if and only if $\omega_{3,4}$ does.
By Fact~\ref{fact:front-omega34}, this is equivalent to $f$ not being a front at any point of that curve.
Under this condition, 
we obtain that 
$\hat\omega_{3,5}=\omega_{3,5}$ and
$\kappa_{3,5}=\tilde\kappa_\nu\omega_{3,5}$.
Thus $\kappa_{3,5}(p)\ne0$ is equivalent to
$\det(\xi f,\eta^3f,\eta^5f)(p)\ne0$.
Proposition~\ref{prop:3-type_edge_intrinsic} and
Theorem~\ref{thm:35-deg2-frontal} prove the assertion.
\end{proof}

\begin{remark}\label{ex:non-generic}
Genericity is needed in Theorem~\ref{thm:intrinsic-criteria}.
The map
\[
f(u,v)=\left(u,\frac{u^2}{2}+\frac{v^3}{6},\frac{v^4}{24}\right)
\]
has a $(3,4)$-cuspidal edge at the origin, as seen by subtracting half the square of the first target coordinate from the second.
Along the singular curve, $\tilde\kappa_\nu=0$ and $\kappa_{3,4}=0$.
At the origin, compatible orientations give $\tilde\kappa_s=\omega_{3,4}=1$, hence
$\kappa_{3,5}(0)=-2/3$.
Thus the metric conditions hold, but the singularity is not a $(3,5)$-cuspidal edge.
This also shows that the correction term
$-\frac23\tilde\kappa_s\omega_{3,4}^{\,2}$ in Definition~\ref{def:beta-delta} can be nonzero.
\end{remark}

\begin{proof}[Proof of Theorem~\ref{thm:intro_D}]
Let $\varphi$ be the local isometry between the induced metrics of $f$
and $g$, so that $\varphi^*ds_g^2=ds_f^2$ and $\bar p=\varphi(p)$.
Suppose that $f$ has a $(3,j)$-cuspidal edge at $p$, where $j=4$ or $5$.
Being of the first kind and having degeneracy order $2$ are intrinsic.
Thus Proposition~\ref{prop:3-type_edge_intrinsic} implies 
that $g$ also has a $3$-type edge at $\bar p$.
The local isometry preserves $\kappa_{3,4}$ and the zero set of $\kappa_{3,5}$.

For $j=4$, genericity and Theorem~\ref{thm:intro_A} give $\kappa_{3,4}(p)\ne0$.
The same theorem applied to $g$ shows that $\bar p$ is a generic $(3,4)$-cuspidal edge.
For $j=5$, Theorem~\ref{thm:intrinsic-criteria} gives
$\kappa_{3,4}\equiv0$ along the singular curve near $p$ and $\kappa_{3,5}(p)\ne0$.
These conditions hold for $g$ near $\bar p$.
Since $\bar p$ is generic, that theorem gives a $(3,5)$-cuspidal edge there.
Interchanging the two frontals proves the converse.
\end{proof}

\begin{remark}
For $j=4$, one genericity assumption is enough.
Any frontal locally isometric to a generic $(3,4)$-cuspidal edge also has a generic $(3,4)$-cuspidal edge at the corresponding point.
For $j=5$, the theorem retains the genericity assumptions on both corresponding points.
\end{remark}

\begin{example}\label{ex:isometric-nongeneric}
The genericity assumption in Theorem~\ref{thm:intro_D} cannot be omitted.
For $j=4,5$, define
\[
f_j(u,v)=\left(
u,\,
\frac12\int_0^v s^2\cos(s^{j-3})\,ds,\,
\frac12\int_0^v s^2\sin(s^{j-3})\,ds
\right).
\]
A unit normal along $f_j$ is
\[
\nu_j(u,v)=\bigl(0,-\sin(v^{j-3}),\cos(v^{j-3})\bigr).
\]
Both maps induce the metric
\[
ds^2_{f_4}=ds^2_{f_5}=du^2+\frac{v^4}{4}\,dv^2,
\]
so the identity map is a local isometry.
Their singular set is $v=0$, their null direction is spanned by $\partial_v$, and their signed area density is $v^2/2$.
Thus every point of the singular curve is of the first kind and has degeneracy order $2$.
Along this curve,
$(\nu_4)_v=(0,-1,0)$ and $(\nu_5)_v=\vect{0}$ hold.
Hence $f_4$ is a front and has a $(3,4)$-cuspidal edge by Theorem~\ref{thm:34-deg2-front}.
The map $f_5$ is not a front at any point of the singular curve.
For the admissible pair $(\xi,\eta)=(\partial_u,\partial_v)$, we have
\[
(f_5)_u=(1,0,0),\qquad
(f_5)_{v^3}=(0,1,0),\qquad
(f_5)_{v^5}=(0,0,12)
\]
along $v=0$.
The fifth-order determinant is $12$, so
Theorem~\ref{thm:35-deg2-frontal} gives a $(3,5)$-cuspidal edge.
Both singular set images are the straight line $u\mapsto(u,0,0)$, and both limiting normal curvatures vanish because $(f_j)_{uu}=0$.
Thus all singular points of both maps are non-generic.
\end{example}

\appendix

\section{Degeneracy order and recognition criteria}
\label{app:recognition}
We prove invariance of degeneracy order and establish the 
recognition criteria for $(3,4)$- and $(3,5)$-cuspidal edges
(Theorems~\ref{thm:34-deg2-front} and \ref{thm:35-deg2-frontal}).

\subsection{Invariance under $\mathcal A$-equivalence}
\label{app:proof_of_deg_n}
We track the changes of the signed area density and the normal vector field 
under source and target diffeomorphisms.

A source coordinate change multiplies the signed area density 
by its nonvanishing Jacobian.
The next lemma gives the target transformation needed 
for Proposition~\ref{prop:A-invariance-degree}.
It also proves invariance of the front condition used 
in Theorems~\ref{thm:34-deg2-front} and \ref{thm:35-deg2-frontal}.

For any invertible matrix $A$, we denote the transpose of $A^{-1}$ by $A^{-T}$.

\begin{lemma}\label{lem:target-diffeo}
Let $f : \Sigma \to \R^3$ be a frontal with unit normal $\nu$.
Let $\lambda$ denote the signed area density of $f$.
Let $\Phi$ be a local diffeomorphism of $\mathbb R^3$,
and let $J(q):=d\Phi_{f(q)}$ $(q\in \Sigma)$ 
denote its Jacobian matrix evaluated along $f$.
Then $\tilde f:=\Phi\circ f$ is a frontal with unit normal
\begin{equation}\label{eq:nu-transform}
\tilde\nu=\frac{J^{-T}\nu}{\|J^{-T}\nu\|},
\end{equation}
where $J^{-T}$ is the transpose of $J^{-1}$.
The signed area density $\tilde\lambda$ of 
$\tilde f$ is written as
\begin{equation}\label{eq:lambda-transform}
\tilde\lambda=\det J\,\|J^{-T}\nu\|\,\lambda.
\end{equation}
Moreover, $\tilde f$ is a front at a point if and only if $f$ is.
\end{lemma}
\begin{proof}
The vector field $\tilde\nu$ in \eqref{eq:nu-transform} is normal to $Jdf$.
The identity
$
(Ja)\times(Jb)=\det J\,J^{-T}(a\times b),
$
together with $f_u\times f_v=\lambda\nu$, gives
\eqref{eq:lambda-transform} by taking the inner product with $\tilde\nu$.
The map
\[
(z,n)\longmapsto
\left(\Phi(z),\frac{(d\Phi_z)^{-T}n}{\|(d\Phi_z)^{-T}n\|}\right)
\]
on $\mathbb R^3\times\mathbb S^2$ is a local diffeomorphism with inverse induced by $\Phi^{-1}$.
It takes $(f,\nu)$ to $(\tilde f,\tilde\nu)$, so it preserves the front condition.
\end{proof}

\begin{proof}[Proof of Proposition~\ref{prop:A-invariance-degree}]
Source and target diffeomorphisms preserve the rank of $df$.
They also multiply the signed area density by a nonvanishing smooth factor, by Lemma~\ref{lem:target-diffeo} and the source transformation above.
This preserves the factorization in Definition~\ref{def:degree-n}, and hence the degeneracy order.
\end{proof}

\subsection{A common normal form}
\label{app:common-normal-form}
We prepare the normal form and smooth remainder lemma 
used in the proofs of the recognition criteria for $(3,4)$- and $(3,5)$-cuspidal edges
(Theorems~\ref{thm:34-deg2-front} and \ref{thm:35-deg2-frontal}).

The next lemma separates the fourth- and fifth-order terms that distinguish the two singularity types.
\begin{lemma}\label{lem:deg2-pre-normal-form}
A $3$-type edge is $\mathcal A$-equivalent to
\begin{equation}\label{eq:criterion-common-normal-form}
f(u,v)=\bigl(v^3,v^4b_1(u)+v^5b_2(u)+v^6b_3(u,v),u\bigr),
\end{equation}
with smooth coefficients.
In this form, $f$ is a front at $(u,0)$ if and only if $b_1(u)\ne0$.
\end{lemma}
\begin{proof}
The form follows from Definition~\ref{def:m-type_edge} by Taylor expanding the coefficient of $v^4$.
Normalizing $(f_v/v^2)\times f_u$ gives a unit normal with
$\nu_v(u,0)=(4b_1(u)/3,0,0)$.
Since $f_v(u,0)=\vect{0}$ and $f_u(u,0)\ne\vect{0}$, this proves the last assertion.
\end{proof}

We use Whitney's lemma to express smooth remainders as functions of the target coordinates.
\begin{fact}[Whitney's lemma {\cite{Whitney}}]\label{fact:whitney-lemma}
Every smooth function $A(u,v)$ can be written
$A(u,v)=A_0(v^2,u)+vA_1(v^2,u)$ with smooth $A_0,A_1$.
\end{fact}

The next lemma removes the smooth remainders in the proofs of Theorems~\ref{thm:34-deg2-front} and~\ref{thm:35-deg2-frontal}.
\begin{lemma}\label{lem:smooth-remainder}
For $(k,N)=(4,6)$ or $(5,8)$ and every smooth $A(u,v)$, there is a smooth target function $P$ such that
\[
v^N A(u,v)=P(v^3,v^k,u),\qquad P(0)=0,\qquad dP(0)=0.
\]
\end{lemma}
\begin{proof}
Set $q=4$ for $k=4$ and $q=8$ for $k=5$.
Repeated applications of Whitney's lemma give the exact decomposition
\[
A(u,v)=\sum_{j=0}^{q-1}v^j A_j(v^q,u)
\]
with smooth $A_j$.
For $(X,Y)=(v^3,v^k)$, the monomials representing $v^{N+j}$ are
\[
(M_0,\ldots,M_3)=(X^2,XY,Y^2,X^3)\quad(k=4)
\]
and
\[
(M_0,\ldots,M_7)
=(XY,X^3,Y^2,X^2Y,X^4,XY^2,X^3Y,Y^3)\quad(k=5).
\]
Set $T_4=Y$ and $T_5=XY$, so that $T_k(v^3,v^k)=v^q$.
Then
\[
P(X,Y,Z)=\sum_{j=0}^{q-1}M_j(X,Y)A_j(T_k(X,Y),Z)
\]
has the required properties, since each $M_j$ has degree at least two.
\end{proof}

\subsection{Proof of Theorem~\ref{thm:34-deg2-front}}
\label{app:proof_of_34_cusp}
The next lemma gives the front criterion for $3$-type edges needed in Theorem~\ref{thm:34-deg2-front}.

\begin{lemma}\label{lem:34-criterion}
A frontal with a $3$-type edge at $p$ has a $(3,4)$-cuspidal edge there if and only if it is a front at $p$.
\end{lemma}
\begin{proof}
The standard $(3,4)$-cuspidal edge is a front, and Lemma~\ref{lem:target-diffeo} shows that this property is preserved under $\mathcal A$-equivalence.
Conversely, in \eqref{eq:criterion-common-normal-form}, the front condition gives $b_1(0)\ne0$.
Dividing the second target coordinate by $b_1(Z)$ yields
\begin{equation}\label{eq:criterion34-common-normal-form_2}
f(u,v)=\bigl(v^3,v^4+v^5c(u)+v^6d(u,v),u\bigr).
\end{equation}
Apply the source change
$v=t-c(u)t^2/4-c(u)^2t^3/16$, followed by the target change
$(X,Y,Z)\mapsto(X+3c(Z)Y/4,Y,Z)$.
Taylor expansion gives the exact smooth remainder
\begin{equation}\label{eq:criterion34-remainder}
f(u,t)=(t^3,t^4,u)+t^6(A(u,t),B(u,t),0).
\end{equation}
By Lemma~\ref{lem:smooth-remainder}, the remainder components are
$P(t^3,t^4,u)$ and $Q(t^3,t^4,u)$, with $dP(0)=dQ(0)=0$.
Hence $f=\Phi\circ f_0$, where $f_0=(t^3,t^4,u)$ and
$\Phi(X,Y,Z)=(X+P,Y+Q,Z)$.
Since $d\Phi(0)$ is the identity, $\Phi$ is a local diffeomorphism.
\end{proof}

\begin{proof}[Proof of Theorem~\ref{thm:34-deg2-front}]
Combine Proposition~\ref{prop:3-type_edge_intrinsic} for $m=3$ with Lemma~\ref{lem:34-criterion}.
\end{proof}

\subsection{Proof of Theorem~\ref{thm:35-deg2-frontal}}
\label{app:proof_of_35_cusp}
The next lemma uses the non-front condition along the singular curve to remove the fourth-order term and prove the criterion needed in Theorem~\ref{thm:35-deg2-frontal}.

\begin{lemma}\label{lem:35-criterion}
A $3$-type edge of a frontal $f$ is a $(3,5)$-cuspidal edge at $p$ if and only if $f$ is not a front at any point of the singular curve near $p$ and
\[
\det(\xi f,\eta^3f,\eta^5f)(p)\ne0,
\]
for a pair satisfying Fact~\ref{fact:criterion-m-type-edge}.
\end{lemma}
\begin{proof}
For $f_0(u,v):=(v^3,v^5,u)$, the normal obtained from
\[
(f_0)_u\times(f_0)_v=v^2(-5v^2,3,0)
\]
has $\nu_v(u,0)=0$, while
$\det((f_0)_u,(f_0)_{v^3},(f_0)_{v^5})=720$.
The non-front condition is preserved under $\mathcal A$-equivalence by Lemma~\ref{lem:target-diffeo}.
Under this condition, changing the admissible pair or applying an $\mathcal A$-equivalence preserves nonvanishing of the fifth-order determinant \cite[Lemmas~2.3 and 2.6]{MSST}.
This proves necessity and permits using the normal form \eqref{eq:criterion-common-normal-form} for sufficiency.

Lemma~\ref{lem:deg2-pre-normal-form} gives $b_1\equiv0$, and the fifth-order determinant is $720b_2(0)$.
Thus $b_2(0)\ne0$.
Dividing the second target coordinate by $b_2(Z)$ and expanding yields
\begin{equation}\label{eq:criterion35-pre-remainder}
f(u,v)=\bigl(v^3,v^5+c_1(u)v^6+c_2(u)v^7+v^8c_3(u,v),u\bigr).
\end{equation}
The source change $v=t-c_2(u)t^3/5-c_2(u)^2t^5/25$ gives
\begin{equation}\label{eq:criterion35-remainder}
f_1(u,t)=t^3-\frac{3c_2(u)}5t^5+t^8A(u,t),\qquad
f_2(u,t)=t^5+c_1(u)t^6+t^8B(u,t),
\end{equation}
with smooth $A,B$.
Lemma~\ref{lem:smooth-remainder} expresses the two remainders as
$P(t^3,t^5,u)$ and $Q(t^3,t^5,u)$, with $dP(0)=dQ(0)=0$.
Define
\[
\Phi(X,Y,Z)=
\left(X-\frac{3c_2(Z)}5Y+P,\,
Y+c_1(Z)X^2+Q,\,Z\right).
\]
Then $f=\Phi\circ f_0$, and $d\Phi(0)$ is upper triangular with diagonal entries $1$.
Thus $\Phi$ is a local diffeomorphism, proving sufficiency.
\end{proof}

\begin{proof}[Proof of Theorem~\ref{thm:35-deg2-frontal}]
By Proposition~\ref{prop:3-type_edge_intrinsic}, a first-kind point of degeneracy order $2$ is exactly a $3$-type edge.
Apply Lemma~\ref{lem:35-criterion}.
\end{proof}

\raggedbottom
\section*{Statements and Declarations}

\subsubsection*{Acknowledgements}
The authors would like to thank 
Professor Masaaki Umehara for helpful comments.
This work was supported by the Research Institute for Mathematical
Sciences, an International Joint Usage/Research Center located in Kyoto
University.

\subsubsection*{Funding}
A.H.\ was supported in part by JSPS KAKENHI Grant Number JP24K06709
from the Japan Society for the Promotion of Science.
K.I.\ was supported in part by JST SPRING, Japan Grant Number JPMJSP2178.

\subsubsection*{Data availability}
Data sharing is not applicable to this article as no datasets were 
generated or analysed during the current study.

\subsubsection*{Conflict of interest}
The authors declare that they have no conflict of interest.

\end{document}